\documentclass[11pt,reqno]{amsart}
\usepackage[letterpaper,textwidth=6.25in,textheight=8.75in,centering]{geometry}
\usepackage{amsmath,amssymb,booktabs,tikz}
\newcommand{\R}{\mathbb R}
\newtheorem{theorem}{Theorem}[section]
\newtheorem{proposition}[theorem]{Proposition}
\newtheorem{lemma}[theorem]{Lemma}
\newtheorem{corollary}[theorem]{Corollary}
\theoremstyle{remark}
\newtheorem{remark}[theorem]{Remark}
\numberwithin{equation}{section}
\allowdisplaybreaks[1]
\title[Oscillatory hyper-Hilbert transforms]{Sharp bounds for oscillatory hyper-Hilbert transforms along planar monomial curves}
\newif\ifnamedversion
\namedversiontrue
\ifnamedversion
\author{Jiecheng Chen}
\address{School of Mathematical Sciences, Zhejiang Normal University, Jinhua 321004, China}
\email{jcchen@zjnu.edu.cn}
\author{Dashan Fan}
\address{School of Mathematical Sciences, Zhejiang Normal University, Jinhua 321004, China; Department of Mathematical Sciences, University of Wisconsin--Milwaukee, Milwaukee, WI 53211, USA}
\email{fan@uwm.edu}
\author{Shaolei Ru}
\address{School of Mathematical Sciences, Zhejiang Normal University, Jinhua 321004, China}
\email{rushaolei@zjnu.edu.cn}
\author{Meng Wang}
\address{School of Mathematical Sciences, Zhejiang University, Hangzhou 310058, China}
\email{mathdreamcn@zju.edu.cn}
\fi
\date{}
\begin{document}
\begin{abstract}
We determine the strong and weak $L^p$ ranges of the one-sided
oscillatory hyper-Hilbert transform along planar monomial curves.
Let $0<\alpha<\beta$, $1<p<\infty$ and $P=\max\{p,p/(p-1)\}$.
For $\beta\ne4\alpha$, the strong and weak $L^p$ ranges
coincide and are given by
\[
 \frac{\alpha}{\beta}\le\frac1P,\quad
 \frac{\alpha}{\beta}\le\frac16+\frac1{3P}.
\]
For $\beta=4\alpha$, the corresponding ranges are $(4/3,4)$
and $[4/3,4)$, respectively.
We obtain both necessary conditions and the failure of weak
type $(4,4)$ at $\beta=4\alpha$ from the same family of test
functions. The proof of sufficiency uses a Sobolev estimate
for averages along a space curve and estimates for products
of square functions near cubic stationary points.
\end{abstract}
\maketitle

\section{Introduction and main result}\label{sec:intro}

Let $0<p_1<p_2$ and $0<\alpha<\beta$. We study the one-sided
oscillatory hyper-Hilbert transform
\begin{equation}\label{eq:operator}
 H_{\alpha,\beta}f(x)
 =\lim_{\varepsilon\downarrow0}
   \int_\varepsilon^1 f(x-\Gamma(t))e^{it^{-\beta}}
                      \frac{dt}{t^{1+\alpha}},
 \quad \Gamma(t)=(t^{p_1},t^{p_2}).
\end{equation}
For $f\in\mathcal S(\R^2)$, the limit exists uniformly in $x$.
All boundedness statements concern the extension of
$H_{\alpha,\beta}$ from $\mathcal S(\R^2)$.

For the operator \eqref{eq:operator}, Chen, Fan, Wang and
Zhu~\cite[Theorem~1 and Remark~4]{CFWZ} proved $L^2$ boundedness
at $\beta=3\alpha$ and $L^p$ boundedness in the range
\begin{equation}\label{eq:old-range}
 \frac{2\beta}{2\beta-3\alpha}<p<\frac{2\beta}{3\alpha},
 \quad \beta>3\alpha.
\end{equation}
Chen, Fan and Zhu~\cite{CFZ} subsequently proved that
$H_{\alpha,\beta}$ is bounded on $L^2$ if and only if
$\beta\ge3\alpha$.

For fixed plane curves $(t,\gamma(t))$, Chen, Damtew and
Zhu~\cite{CDZ2017} and Li and Yu~\cite{LiYu2018} obtained
\eqref{eq:old-range} and the $L^2$ estimate at $\beta=3\alpha$
under different assumptions on $\gamma$. Folch-Gabayet and
S\'aenz~\cite{FGS} gave sufficient conditions on the phase and
amplitude for $L^2$ boundedness along convex plane curves.
Chen, Fan and Wang~\cite{CFW2019} proved $L^p$ estimates for
certain curves depending on $x$ in dimensions two and three.

For the two-sided operators along $(t,|t|^k)$ and
$(t,|t|^k\operatorname{sgn}t)$, $k\ge2$,
Chandarana~\cite[Theorem~1]{Chandarana} proved that $L^2$ boundedness
is equivalent to $\beta\ge3\alpha$.
For well-curved curves in $\R^d$, Laghi and
Lyall~\cite[Theorem~1.1]{LL} obtained the sharp condition
$\beta\ge(d+1)\alpha$.

We prove that for every $\beta>3\alpha$ the strong type
range of $H_{\alpha,\beta}$ extends beyond both endpoints
of \eqref{eq:old-range}. To state the result, set
\begin{equation}\label{eq:sharp-endpoints}
 p_+=
 \begin{cases}
  \displaystyle\frac{2\beta}{6\alpha-\beta},
      & 3\alpha<\beta\le4\alpha,\\[5pt]
  \displaystyle\frac{\beta}{\alpha},
      & \beta>4\alpha,
 \end{cases}
 \quad
 p_-=\frac{p_+}{p_+-1}.
\end{equation}

\begin{theorem}\label{thm:main}
Let $0<p_1<p_2$, $0<\alpha<\beta$, and $1<p<\infty$.
\begin{enumerate}
\renewcommand{\labelenumi}{\textup{(\roman{enumi})}}

\item If $\beta>3\alpha$ and $\beta\ne4\alpha$, then
$H_{\alpha,\beta}$ is bounded on $L^p$ for $p_-\le p\le p_+$
and is not of weak type $(p,p)$ outside this interval.

\item If $\beta=4\alpha$, then $H_{\alpha,\beta}$ is bounded
on $L^p$ if and only if $4/3<p<4$. At the two endpoints,
\begin{align}
 H_{\alpha,\beta}\colon L^{4/3}(\R^2)
   &\longrightarrow L^{4/3,\infty}(\R^2)
     \quad\text{is bounded},   \label{eq:main-corner-lower}\\
 H_{\alpha,\beta}\colon L^4(\R^2)
   &\longrightarrow L^{4,\infty}(\R^2)
     \quad\text{is unbounded}. \label{eq:main-corner}
\end{align}
No weak $(p,p)$ estimate holds for $p<4/3$ or $p>4$.

\item If $\beta=3\alpha$, then $H_{\alpha,\beta}$ is bounded
on $L^2$ and is not of weak type $(p,p)$ for any
$1<p<\infty$ with $p\ne2$.

\item If $\alpha<\beta<3\alpha$, then $H_{\alpha,\beta}$ is
not of weak type $(p,p)$ for any $1<p<\infty$.
\end{enumerate}
\end{theorem}

Here weak type $(p,p)$ means boundedness from all of $L^p(\R^2)$
to $L^{p,\infty}(\R^2)$, with quasi-norm
\begin{equation}\label{eq:weak-norm}
 \|g\|_{L^{p,\infty}}
 =\sup_{t>0}t\,\bigl|\{x\in\R^2:|g(x)|>t\}\bigr|^{1/p}.
\end{equation}

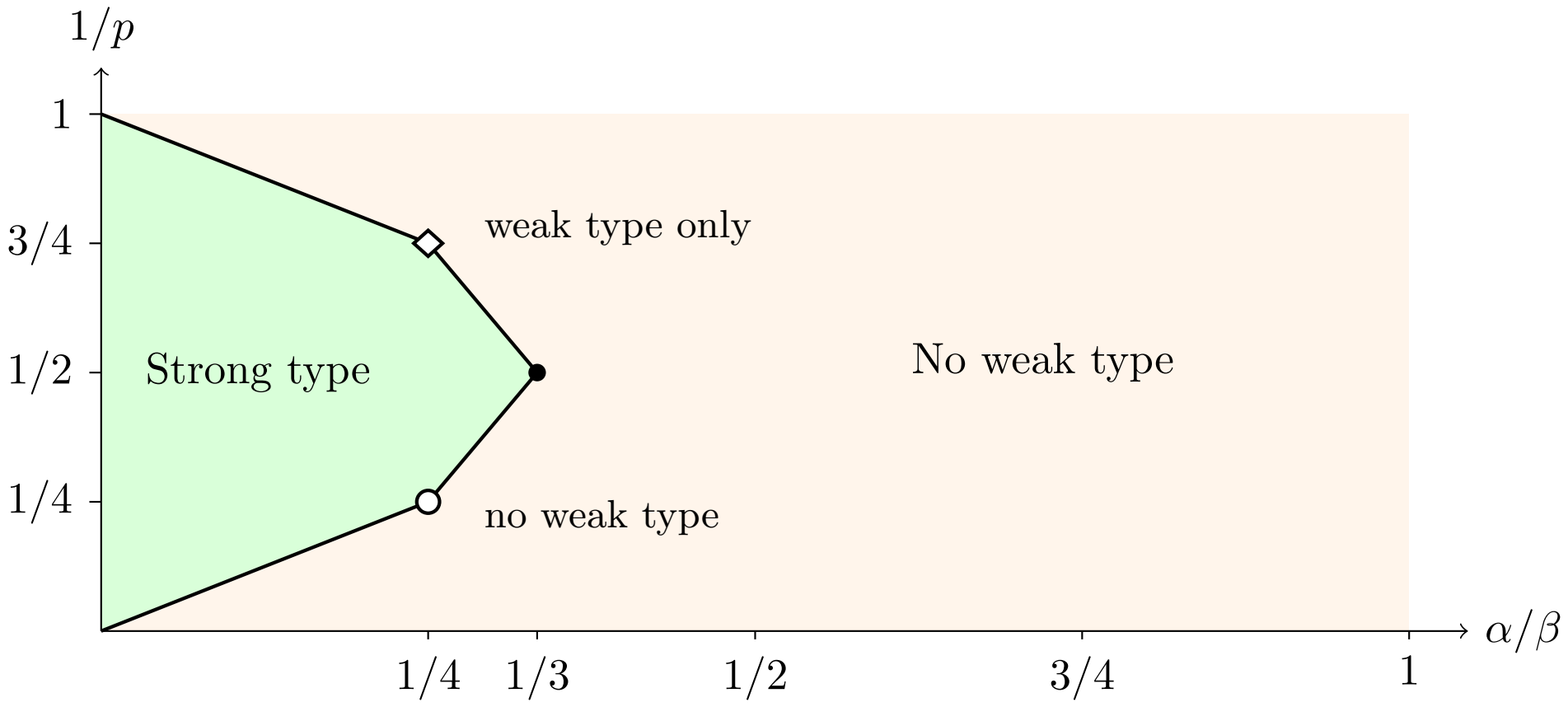
\begin{figure}[htbp]
\centering
\begin{tikzpicture}[x=10.5cm,y=4.15cm,font=\small]
\fill[orange!8] (0,0) rectangle (1,1);
\fill[green!15] (0,0)--(.25,.25)--(1/3,.5)--(.25,.75)--(0,1)--cycle;
\draw[->] (0,0)--(1.045,0) node[right] {$\alpha/\beta$};
\draw[->] (0,0)--(0,1.09) node[above] {$1/p$};
\draw[thick] (0,0)--(.25,.25)--(1/3,.5)--(.25,.75)--(0,1);
\foreach \x/\txt in {.25/{1/4},.33333/{1/3},.50/{1/2},.75/{3/4},1/{1}}
  \draw (\x,0)--++(0,-.016) node[below] {$\txt$};
\foreach \y/\txt in {.25/{1/4},.50/{1/2},.75/{3/4},1/{1}}
  \draw (0,\y)--++(-.009,0) node[left] {$\txt$};
\node at (.12,.50) {Strong type};
\node at (.72,.52) {No weak type};
\draw[thick,fill=white] (.25,.25) circle (2.6pt);
\draw[thick,fill=white] (.25,.775)--(.261,.75)--(.25,.725)--(.239,.75)--cycle;
\fill (1/3,.5) circle (2pt);
\node[anchor=west] at (.28,.78) {\footnotesize weak type only};
\node[anchor=west] at (.28,.22) {\footnotesize no weak type};
\end{tikzpicture}
\caption{The ranges in the open unit square.
The boundary of the shaded strong-type region is included except
at the diamond ($p=4/3$) and the open circle ($p=4$).}
\label{fig:range}
\end{figure}

Write $p'=p/(p-1)$ and $P=\max\{p,p'\}$.
In Section~\ref{sec:necessary} we show that if
$H_{\alpha,\beta}$ is of weak type $(p,p)$, then
\begin{equation}\label{eq:range}
 \frac{\alpha}{\beta}\le\frac1P,\quad
 \frac{\alpha}{\beta}\le\frac16+\frac1{3P}.
\end{equation}
The second inequality is stronger for $P<4$ and the first
for $P>4$. The two bounds agree at $P=4$.
For $\beta>3\alpha$, \eqref{eq:range} is equivalent to
$p_-\le p\le p_+$.
See Table~\ref{tab:classification} and Figure~\ref{fig:range}.

\begin{table}[htbp]
\centering\small
\caption{Strong and weak ranges for $H_{\alpha,\beta}$,
with $p_\pm$ as in \eqref{eq:sharp-endpoints}.}
\label{tab:classification}
\begin{tabular}{@{}lcc@{}}\toprule
Parameters & Strong type $(p,p)$ & Weak type $(p,p)$\\\midrule
$\alpha<\beta<3\alpha$ & $\varnothing$ & $\varnothing$\\
$\beta=3\alpha$ & $\{2\}$ & $\{2\}$\\
$3\alpha<\beta<4\alpha$ & $[p_-,p_+]$ & $[p_-,p_+]$\\
$\beta=4\alpha$ & $(4/3,4)$ & $[4/3,4)$\\
$\beta>4\alpha$ & $[\beta/(\beta-\alpha),\,\beta/\alpha]$
                 & $[\beta/(\beta-\alpha),\,\beta/\alpha]$\\\bottomrule
\end{tabular}
\end{table}

\subsection{Normalization and dyadic decomposition}

The convergence in \eqref{eq:operator} for $f\in\mathcal S(\R^2)$
follows by integration by parts. If $\alpha\ge\beta$, the integral
need not converge, as is seen by taking $f$ equal to one near $x$
and making the change of variables $v=t^{-\beta}$.

The substitution $r=t^{p_1}$ replaces $(p_1,p_2)$ by $(1,p_2/p_1)$
and $(\alpha,\beta)$ by $(\alpha/p_1,\beta/p_1)$, and introduces the
factor $1/p_1$. Since $\alpha/\beta$ is unchanged, we write
\[
 \Gamma(t)=(t,t^m),\quad m=p_2/p_1>1,\quad T=H_{\alpha,\beta},
\]
where $\alpha,\beta$ now denote the normalized parameters.

With the usual complex $L^2$ pairing, the formal adjoint satisfies
\begin{equation}\label{eq:adjoint}
 T^*=\mathcal J T\mathcal J,
 \quad \mathcal Jf(x)=\overline{f(-x)}.
\end{equation}
Thus an $L^p$ bound for $T$ gives an $L^{p'}$ bound for $T$.

Let $\tau_j=2^{-j}$, $\lambda_j=\tau_j^{-\beta}$, and
$E_j=\operatorname{diag}(\tau_j,\tau_j^m)$. Choose
$\vartheta\in C_c^\infty((1/2,2))$ such that
$\sum_{j\in\mathbb Z}\vartheta(2^jt)=1$ for $t>0$.
For $j\ge1$, the substitution $t=\tau_j s$ in the $j$th dyadic
piece gives
\begin{equation}\label{eq:dyadic}
 T_jf(x)=\tau_j^{-\alpha}
 \int_I b(s)e^{i\lambda_j s^{-\beta}}f(x-E_j\Gamma(s))\,ds,
\end{equation}
where $I=[1/2,2]$ and $b(s)=s^{-1-\alpha}\vartheta(s)$.
Let $T_0$ be the term with cutoff $\vartheta(t)$ on $(0,1]$.
It is convolution with a finite measure. On $(0,1]$ the remainder
\[
 r_N(t)=1-\sum_{j=0}^N\vartheta(2^jt)
\]
vanishes for $t\ge2^{-N}$ and satisfies $|r_N(t)|+t|r_N'(t)|\lesssim1$.
Integration by parts gives, for $f\in\mathcal S(\R^2)$,
\begin{equation}\label{eq:dyadic-limit}
 \left\|Tf-T_0f-\sum_{j=1}^N T_jf\right\|_\infty
 \lesssim_f\int_0^{2^{-N}}t^{\beta-\alpha-1}\,dt
 \lesssim_f 2^{-N(\beta-\alpha)}.
\end{equation}

We use the Fourier transform
$\widehat f(\xi)=\int_{\R^2}e^{-2\pi i x\cdot\xi}f(x)\,dx$.
The multiplier of $T_j$ is
\begin{equation}\label{eq:normalized-phase}
 \tau_j^{-\alpha}\int_I b(s)e^{i\lambda_j\Phi(s,\eta_j(\xi))}\,ds,
\end{equation}
where
\[
 \Phi(s,\eta)=s^{-\beta}+\eta\cdot\Gamma(s),
 \quad \eta_j(\xi)=-\frac{2\pi}{\lambda_j}E_j\xi.
\]

The conditions in \eqref{eq:range} are also necessary for the
$L^P\to L^P_{\alpha/\beta}$ estimate for averages along
nondegenerate curves in $\R^3$ (see Beltran, Guo, Hickman and
Seeger~\cite[Proposition~1.2]{BGHS}).
In Section~\ref{sec:necessary} we obtain both conditions
from the same family of test functions.
At $\beta=4\alpha$, we choose the widths of their supports
so that \eqref{eq:need-coherence} holds on the same rectangle
at different scales. This gives \eqref{eq:main-corner}.

By the Sobolev estimates of Ko, Lee and
Oh~\cite[Theorem~1.1 and the discussion following it]{KLO}
for averages along $(s,s^m,s^{-\beta})$ and the argument
in Section~\ref{sec:above}, we have
\[
 \|T_j\|_{P\to P}\lesssim_{P,\sigma}\lambda_j^{\alpha/\beta-\sigma},
 \quad 0<\sigma<\min\left\{\frac1P,\frac16+\frac1{3P}\right\}.
\]
If both inequalities in \eqref{eq:range} are strict, we may take
$\sigma>\alpha/\beta$. Summation in $j$ and \eqref{eq:adjoint}
give the $L^p$ bound.
For $P>4$ we may also take $\sigma=1/P$.
If in addition $\alpha/\beta=1/P$, we use a sharp-function
estimate to sum over $j$ in Section~\ref{sec:above}.

For $3\alpha\le\beta\le4\alpha$, let $2\le p\le4$ satisfy
\[
 \frac{\alpha}{\beta}=\frac16+\frac1{3p}.
\]
In Section~\ref{sec:fold} we decompose the multiplier of
$T_j$ into layers near the curve of cubic stationary points
and prove \eqref{eq:layer-four} uniformly over the layers.
For $p<4$, we can sum over the layers by \eqref{eq:layer-p}.
At $p=4$, we can no longer sum in this way.
In Section~\ref{sec:corner} we estimate products from
different layers to prove \eqref{eq:corner-test} and obtain
\eqref{eq:main-corner-lower} by duality.

\section{Necessary conditions and the endpoint counterexample}\label{sec:necessary}

We use the normalization $\Gamma(t)=(t,t^m)$ from the introduction.
Suppose that $T$ is of weak type $(p,p)$. Then
\begin{equation}\label{eq:packet-test-pair}
 \|Tf\|_{P,\infty}\lesssim_p |E|^{1/P},
 \quad P=\max\{p,p'\},
\end{equation}
whenever $f\in C_c^\infty(\R^2)$, $|f|\le\mathbf1_E$ and $|E|<\infty$.
For $p\ge2$ this follows at once from the weak type estimate.
If $1<p<2$, then $T^*$ is also of weak type $(p,p)$ by
\eqref{eq:adjoint}. Thus for $g\in C_c^\infty(\R^2)$,
\[
 |\langle Tf,g\rangle|
 \le \int_E |T^*g|
 \le p'|E|^{1/p'}\|T^*g\|_{p,\infty}
 \lesssim_p |E|^{1/p'}\|g\|_p.
\]
Hence $\|Tf\|_{p'}\lesssim_p |E|^{1/p'}$, which gives
\eqref{eq:packet-test-pair}.

\subsection{The two necessary conditions}

Fix $0<d_0<1/8$. For $0<\tau\ll1$ and $\tau^{\beta/3}\le d\le d_0$,
let
\[
 h=\frac{\tau^{1+\beta}}{d^2}\le\tau d,\quad
 Q=[-ch,ch]\times[-1/2,1/2],
\]
where $0<c<1/4$ will be chosen independently of $\tau$ and $d$.
Choose $\asymp d^{-1}$ points $v$ in $[5\tau/4,7\tau/4]$ spaced
by $\tau d$. Put
\[
 \mu_v=\frac{\beta(\beta+1)}{m(m-1)}v^{-\beta-m},
 \quad P_v(t)=t^{-\beta}-\mu_vt^m,
\]
so that $P_v''(v)=0$.

Take $\eta,\psi\in C_c^\infty(\R)$ with $0\le\eta,\psi\le1$,
$\eta\not\equiv0$, $\operatorname{supp}\eta\subset(-1/4,1/4)$
and $\psi=1$ on $[-1,1]$. For $y_1<0$ define
\[
 F_v(y)=\eta\left(\frac{-y_1-v}{\tau d}\right)\psi(y_2)
        e^{-iP_v(-y_1)+i\mu_vy_2},
\]
and set $F_v(y)=0$ for $y_1\ge0$. The supports of the $F_v$ have
disjoint projections onto the first coordinate, all in $(-2\tau,-\tau)$.
In particular,
\begin{equation}\label{eq:need-packet-norm}
 \|F_v\|_p^p\asymp\tau d,\quad
 \left|\bigcup_v\operatorname{supp}F_v\right|\asymp\tau.
\end{equation}

We claim that
\begin{equation}\label{eq:need-coherence}
 |TF_v(x)|\asymp\tau^{-\alpha}d,\quad x\in Q.
\end{equation}
Indeed, for $x\in Q$ the first cutoff requires
$|t-x_1-v|<\tau d/4$. Since $|x_1|\le ch\le c\tau d$,
we have $\tau<t<2\tau$ and $|x_2-t^m|\le1/2+(2\tau)^m\le1$
for small $\tau$. Thus
\[
 TF_v(x)=e^{i\mu_vx_2}\int_\tau^{2\tau}
 \eta\left(\frac{t-x_1-v}{\tau d}\right)
 e^{i(P_v(t)-P_v(t-x_1))}\frac{dt}{t^{1+\alpha}}.
\]
On the support of the integrand, $|s-v|\lesssim\tau d$ for every
$s$ between $t-x_1$ and $t$. Since $P_v''(v)=0$ and
$\sup_{\tau\le s\le2\tau}|P_v'''(s)|\lesssim\tau^{-\beta-3}$, we have
\[
 \begin{aligned}
 |P_v(t)-P_v(t-x_1)-x_1P_v'(v)|
 &=\left|\int_{t-x_1}^t (P_v'(s)-P_v'(v))\,ds\right|\\
 &\lesssim |x_1|\tau^{-\beta-3}(\tau d)^2
 \le ch\tau^{-\beta-1}d^2=c.
 \end{aligned}
\]
Choose $c$ so that the phase difference is at most $\pi/3$.
Multiplying by $e^{-i(\mu_vx_2+x_1P_v'(v))}$ and taking real parts gives
\[
 |TF_v(x)|\ge\frac12\int_\tau^{2\tau}
 \eta\left(\frac{t-x_1-v}{\tau d}\right)\frac{dt}{t^{1+\alpha}}
 \asymp\tau^{-\alpha}d.
\]
The upper bound follows by taking absolute values inside the integral.

By Khintchine's inequality and \eqref{eq:need-coherence}, for independent
symmetric signs $\varepsilon_v$ we have
\[
 \mathbb E\int_Q\left|\sum_v\varepsilon_vTF_v(x)\right|\,dx
 \asymp\int_Q\left(\sum_v|TF_v(x)|^2\right)^{1/2}dx
 \asymp\tau^{-\alpha}d^{1/2}|Q|.
\]
Thus we can choose the signs so that $f=\sum_v\varepsilon_vF_v$
satisfies
\[
 \tau^{-\alpha}d^{1/2}|Q|
 \lesssim\int_Q|Tf|
 \le P'|Q|^{1/P'}\|Tf\|_{P,\infty}
 \lesssim_p |Q|^{1/P'}\tau^{1/P},
\]
where the last inequality follows from \eqref{eq:packet-test-pair},
\eqref{eq:need-packet-norm} and the disjointness of the supports.
Since $|Q|=2ch$, we obtain
\[
 \tau^{\beta/P-\alpha}d^{1/2-2/P}\lesssim_p1.
\]
Taking $d=d_0$ and $d=\tau^{\beta/3}$ in turn and letting
$\tau\downarrow0$ gives
\[
 \alpha\le\frac{\beta}{P},\quad
 \alpha\le\frac{\beta}{6}+\frac{\beta}{3P},
\]
as asserted in \eqref{eq:range}.

\subsection{The endpoint counterexample}

When $P=4$, the factor $d^{1/2-2/P}$ equals one. We choose $d$
at each scale so that \eqref{eq:need-coherence} holds on the same
rectangle $Q$.

Fix $\beta>0$. For $h>0$ sufficiently small, set
$d_j=(\tau_j^{1+\beta}/h)^{1/2}$, where $\tau_j=2^{-j}$.
We take all $j$ for which
$\tau_j^{\beta/3}\le d_j\le d_0$, or equivalently,
\[
 h^{1/(1+\beta/3)}\le\tau_j\le(d_0^2h)^{1/(1+\beta)}.
\]
The number $N$ of such indices satisfies $N\asymp\log(1/h)$.
Write $F_{j,v}$ for the functions constructed above with
$(\tau,d)=(\tau_j,d_j)$. Their supports are disjoint also for
distinct $j$, since the intervals $(-2\tau_j,-\tau_j)$ are disjoint.

For $2<p\le4$, put
\[
 \alpha=\frac{\beta}{6}+\frac{\beta}{3p},\quad
 f_h=\sum_{j,v}\varepsilon_{j,v}\tau_j^{-1/p}F_{j,v}.
\]
By \eqref{eq:need-packet-norm}, for any choice of signs,
\[
 \|f_h\|_p^p=\sum_j\tau_j^{-1}\sum_v\|F_{j,v}\|_p^p\asymp N.
\]
For $x\in Q$, \eqref{eq:need-coherence} gives
\[
 \begin{aligned}
 \left(\sum_v|\tau_j^{-1/p}TF_{j,v}(x)|^2\right)^{1/2}
 &\asymp\tau_j^{-\alpha-1/p}d_j^{1/2}\\
 &=h^{-1/4}\tau_j^{-(1+\beta/3)(1/p-1/4)}
 \ge h^{-1/4}.
 \end{aligned}
\]
Applying Khintchine's inequality to the sum over $j,v$, we can
choose the signs so that
\[
 N^{1/2}h^{-1/4}|Q|\lesssim\int_Q|Tf_h|
 \le p'|Q|^{1/p'}\|\mathbf1_Q Tf_h\|_{p,\infty}.
\]
Consequently,
\begin{equation}\label{eq:need-many}
 \frac{\|\mathbf1_Q Tf_h\|_{p,\infty}}{\|f_h\|_p}
 \gtrsim N^{1/2-1/p}h^{1/p-1/4}.
\end{equation}
The constants are uniform for $3\le p\le4$, since $\beta$ is fixed
and $\alpha$ ranges over a compact interval.

At $p=4$ we have $\beta=4\alpha$, and the right-hand side of
\eqref{eq:need-many} is $N^{1/4}\to\infty$ as $h\downarrow0$.
This proves \eqref{eq:main-corner}. By \eqref{eq:adjoint}, boundedness
on $L^{4/3}$ would imply boundedness on $L^4$, so the strong estimate
at $4/3$ also fails.

\begin{corollary}\label{cor:need-quantitative}
Let $T_\varepsilon$ denote the integral in \eqref{eq:operator}
over $(\varepsilon,1)$. If $\beta=4\alpha$, then for every
sufficiently small $\varepsilon>0$,
\[
 \|T_\varepsilon\|_{L^4\to L^{4,\infty}}
 \gtrsim \bigl(\log(1/\varepsilon)\bigr)^{1/4}.
\]
For fixed $\beta>0$ and $\alpha(p)=\beta/6+\beta/(3p)$,
\[
 \|H_{\alpha(p),\beta}\|_{L^p\to L^{p,\infty}}
 \gtrsim (4-p)^{-1/4}\quad (p\uparrow4).
\]
\end{corollary}

\begin{proof}
First suppose $p_1=1$ and take $h=\varepsilon$. For $x\in Q$,
$F_{j,v}(x-\Gamma(t))$ vanishes unless $\tau_j<t<2\tau_j$, and
\[
 \tau_j\ge h^{1/(1+\beta/3)}>h.
\]
Thus $T_\varepsilon f_h=Tf_h$ on $Q$. The first assertion follows
from \eqref{eq:need-many} at $p=4$ and $N\asymp\log(1/\varepsilon)$.

For the second assertion take $h=\exp(-1/(4-p))$. Then
$N\asymp(4-p)^{-1}$ and $h^{1/p-1/4}=e^{-1/(4p)}$.
By \eqref{eq:need-many},
\[
 \|H_{\alpha(p),\beta}\|_{L^p\to L^{p,\infty}}
 \gtrsim (4-p)^{-1/4}(4-p)^{(4-p)/(4p)}
 \asymp (4-p)^{-1/4},
\]
since $(4-p)^{(4-p)/(4p)}\to1$ as $p\uparrow4$.

For general $p_1$, the substitution $r=t^{p_1}$ introduces the
factor $1/p_1$, preserves $\alpha/\beta$ and replaces $\varepsilon$
by $\varepsilon^{p_1}$. Both bounds therefore hold in the original
parametrization.
\end{proof}

\section{The case $\beta>4\alpha$}\label{sec:above}

Let $p=\beta/\alpha>4$. It suffices to prove that $T$ is bounded
on $L^p$. The bound on $L^{p'}$ then follows from \eqref{eq:adjoint},
and interpolation gives the bounds for all intermediate exponents.

\subsection{Averages along a space curve}

For the estimates at a single scale we assume only $0<\alpha<\beta$.
Choose $c>0$ so small that $|\Phi_s(s,\eta)|\gtrsim1$ for
$s\in\operatorname{supp}b$ and $|\eta|\le2c$. Let $\chi_{\rm low}$
be a smooth cutoff supported in this ball and equal to one for
$|\eta|\le c$.

For the part of $T_j$ with cutoff $\chi_{\rm low}(\eta_j(\xi))$,
one integration by parts in \eqref{eq:normalized-phase} and
Plancherel's theorem give an $L^2$ bound of
$O(\tau_j^{-\alpha}\lambda_j^{-1})$. By \eqref{eq:dyadic} the
$L^\infty$ bound is $O(\tau_j^{-\alpha})$, since the cutoff kernel
has uniformly bounded $L^1$ norm. Interpolation gives an $L^r$
bound of $O(\tau_j^{-\alpha}\lambda_j^{-2/r})$ for $2\le r<\infty$.

Write $1-\chi_{\rm low}=\sum_{n\ge0}\chi_n$, where $\chi_n$ is
supported in $|\eta|\asymp2^n$ and the derivatives of
$\chi_n(2^n\cdot)$ are bounded uniformly in $n$. Put
\[
 \widehat{S_{jn}f}(\xi)
 =\tau_j^\alpha\chi_n(\eta_j(\xi))\widehat{T_jf}(\xi).
\]
We claim that
\begin{equation}\label{above:slice}
 \|S_{jn}\|_{L^r\to L^r}\lesssim_r (2^n\lambda_j)^{-1/r},
 \quad 4<r<\infty.
\end{equation}
Consider the average
\[
 \mathcal A F(y,z)=\int_I b(s)F(y-\Gamma(s),z-s^{-\beta})\,ds
\]
along the curve $\widetilde\Gamma(s)=(s,s^m,s^{-\beta})$ in $\R^3$.
Since
\[
 |\det(\widetilde\Gamma',\widetilde\Gamma'',\widetilde\Gamma''')|
 =\beta m(m-1)(\beta+1)(\beta+m)s^{m-\beta-5},
\]
the curve is nondegenerate on $I$. By Ko, Lee and
Oh~\cite[Theorem~1.1]{KLO}, $\mathcal A$ maps $L^r(\R^3)$ into
$L^r_{1/r}(\R^3)$ for $4<r<\infty$.

Let
\[
 \widehat g(\xi)=\chi_n(-2\pi\xi/\lambda_j)
                    \widehat{f(E_j\cdot)}(\xi),\quad
 F(y,z)=g(y)e^{-i\lambda_jz}\phi(z),
\]
where $\phi\in C_c^\infty(\R)$ equals one on $[-2^\beta,1]$.
For $0\le z\le1$ and $s\in I$, we have $z-s^{-\beta}\in[-2^\beta,1]$.
Hence \eqref{eq:dyadic} gives
\[
 \mathcal A F(y,z)=e^{-i\lambda_jz}(S_{jn}f)(E_jy),
 \quad 0\le z\le1.
\]
On the support of $\widehat{\mathcal A F}(\xi,\zeta)$ we have
$|\xi|\asymp 2^n\lambda_j$, so $|(\xi,\zeta)|\gtrsim 2^n\lambda_j$.
The Mihlin multiplier theorem and the Sobolev estimate give
\[
 \begin{aligned}
 |\det E_j|^{-1/r}\|S_{jn}f\|_r
 &\le \|\mathcal A F\|_r
 \lesssim_r (2^n\lambda_j)^{-1/r}\|\mathcal A F\|_{L^r_{1/r}}\\
 &\lesssim_r (2^n\lambda_j)^{-1/r}\|F\|_r
 \lesssim_r (2^n\lambda_j)^{-1/r}|\det E_j|^{-1/r}\|f\|_r.
 \end{aligned}
\]
Here we used the uniform $L^1$ bound for the kernel of
$\chi_n(-2\pi\,\cdot/\lambda_j)$. This proves \eqref{above:slice}.

By the determinant formula above, for $s\in I$,
\[
 \left\{
 \begin{aligned}
 \max_{1\le k\le3}|\partial_s^k\Phi(s,\eta)|
 &\gtrsim1+|\eta|,\\
 |\partial_s^k\Phi(s,\eta)|
 &\lesssim_k1+|\eta|,\quad 1\le k\le4.
 \end{aligned}
 \right.
\]
Thus on each sufficiently short subinterval of $I$,
the lower bound holds for some fixed $k$.
Integration by parts or van der Corput's lemma, followed by
Plancherel, gives
\[
 \|S_{jn}\|_{2\to2}\lesssim(2^n\lambda_j)^{-1/3}.
\]
For $2<r\le4<q<\infty$, let $1/r=(1-\theta)/2+\theta/q$.
Since
\[
 \frac{1-\theta}{3}+\frac{\theta}{q}
 \longrightarrow\frac16+\frac1{3r}
 \quad(q\downarrow4),
\]
interpolation with \eqref{above:slice} gives
\[
 \|S_{jn}\|_{r\to r}\lesssim_{r,\sigma}(2^n\lambda_j)^{-\sigma},
 \quad 0<\sigma<\frac16+\frac1{3r}.
\]
For $r=2$ take $\sigma=1/3$, and for $4<r<\infty$ take $\sigma=1/r$.
Together with the low frequency bound, this gives
\[
 \|\tau_j^\alpha T_j\|_{r\to r}
 \lesssim_{r,\sigma}\lambda_j^{-2/r}
     +\sum_{n\ge0}(2^n\lambda_j)^{-\sigma}
 \lesssim_\sigma\lambda_j^{-\sigma}.
\]
For $p=\beta/\alpha>4$, we have $\tau_j^{-\alpha}=\lambda_j^{1/p}$.
The low frequency bound at $r=p$ is therefore
$O(\lambda_j^{-1/p})$, summable in $j$.

\subsection{Summation over dyadic scales}

At $r=p$ the factor $\lambda_j^{1/p}$ in $T_j$ cancels the
$\lambda_j^{-1/p}$ in \eqref{above:slice}. To sum over $j$, we
prove that for each $n\ge0$ and every finite sequence $(f_j)$,
\begin{equation}\label{above:sum}
 \left\|\sum_j\lambda_j^{1/p}|S_{jn}f_j|\right\|_p
 \lesssim_p 2^{-n/p}\left(\sum_j\|f_j\|_p^p\right)^{1/p}.
\end{equation}

For a related argument with cubes, see Pramanik, Rogers and
Seeger~\cite[Proof of Theorem~2.1]{PRS}.

Fix $n$ and choose $q=q(p)$ with $4<q<p$. Write $S_j=S_{jn}$.
Consider open rectangles $Q$ with sides parallel to the axes and of lengths
$2^{-n}r^{\beta+1}$ and $2^{-n}r^{\beta+m}$, where $r>0$.
For $r=\tau_j$ these are the length scales of the kernel of
$\chi_n(\eta_j(\cdot))$. We first show that if $R=2^jr\ge1$, then
\begin{equation}\label{above:local}
 \frac1{|Q|}\int_Q|S_jh|
 \lesssim (\lambda_j^{-1}+R^{-(\beta+1)})^{1/q}\|h\|_\infty.
\end{equation}

Let $U=3Q-E_j\Gamma(I)$, where $3Q$ is the concentric rectangle
with three times the side lengths of $Q$. Under the dilation that
takes $Q$ to a unit square, the image of $E_j\Gamma(I)$ has length
at most a constant times
\[
 2^n\left(\frac{\tau_j}{r^{\beta+1}}
          +\frac{\tau_j^m}{r^{\beta+m}}\right)
 =2^n\lambda_j\big(R^{-(\beta+1)}+R^{-(\beta+m)}\big)
 \lesssim 2^n\lambda_j R^{-(\beta+1)}.
\]
Divide this curve into arcs of length one and a possibly shorter
last arc. Each arc contributes a bounded area to the image of $U$.
Hence
\[
 \frac{|U|}{|Q|}\lesssim 1+2^n\lambda_j R^{-(\beta+1)}.
\]
By H\"older's inequality and \eqref{above:slice},
\[
 \frac1{|Q|}\int_Q|S_j(h\mathbf1_U)|
 \lesssim (2^n\lambda_j)^{-1/q}
 \left(\frac{|U|}{|Q|}\right)^{1/q}\|h\|_\infty.
\]
By \eqref{eq:dyadic}, $T_j(h\mathbf1_{U^c})$ vanishes on $3Q$ and
$\lambda_j^{-1/p}\|T_j(h\mathbf1_{U^c})\|_\infty\lesssim\|h\|_\infty$.
The ratios of the side lengths of $Q$ to the corresponding kernel
scales are $R^{\beta+1}$ and $R^{\beta+m}$. The rapid decay of the
rescaled cutoff kernel therefore gives
\[
 \sup_{x\in Q}|S_j(h\mathbf1_{U^c})(x)|
 \lesssim_N R^{-N}\|h\|_\infty
 \quad (N>0).
\]
This proves \eqref{above:local}.

For the rectangles $Q$ above, let
\[
 Mh(x)=\sup_{Q\ni x}\frac1{|Q|}\int_Q|h(y)|\,dy,
 \quad
 G^\#(x)=\sup_{Q\ni x}\frac1{|Q|}\int_Q|G(y)-G_Q|\,dy,
\]
where $G_Q=|Q|^{-1}\int_Q G(y)\,dy$.
For $n=0$ these rectangles are balls for the dilations
$(x_1,x_2)\mapsto(r^{\beta+1}x_1,r^{\beta+m}x_2)$.
For $h\in L^q$ and $G\in L^p$, we have
\[
 \|Mh\|_q\lesssim_q\|h\|_q,\quad
 \|G\|_p\lesssim_p\|G^\#\|_p.
\]
The first inequality follows from \cite[Chapter~I, Theorem~1]{Stein}.
For the Fefferman--Stein inequality, the dyadic argument in
\cite[Chapter~IV, Section~3]{Stein} applies to rectangles of side lengths
\[
 2^{-\lfloor k(\beta+1)\rfloor},\quad
 2^{-\lfloor k(\beta+m)\rfloor},\quad k\in\mathbb Z.
\]
These dyadic partitions are nested. Each parent has at most
$2^{\lceil\beta+1\rceil+\lceil\beta+m\rceil}$ children of equal area.
Each such rectangle $Q'$ lies in the concentric rectangle $Q$
with $r=2^{1-k}$. Since $|Q|\asymp|Q'|$,
\[
 \frac1{|Q'|}\int_{Q'}|G-G_{Q'}|
 \lesssim\frac1{|Q|}\int_Q|G-G_Q|.
\]
The constants are independent of $n$, since
\[
 \frac1{|Q|}\int_Q h(y)\,dy
 =\frac1{|2^nQ|}\int_{2^nQ}h(2^{-n}y)\,dy
\]
and $2^nQ=\{2^ny:y\in Q\}$ has side lengths $r^{\beta+1}$
and $r^{\beta+m}$.

Let $I_0=[1,\infty)$ and $I_k=[2^{-k},2^{1-k})$ for $k\ge1$. Put
\[
 V_{jk}h(x)=\sup_{\substack{Q\ni x\\r\in I_k}}
 \frac1{|Q|^2}\int_Q\int_Q|S_jh(y)-S_jh(z)|\,dy\,dz.
\]
Since $V_{jk}h\le2M(S_jh)$, \eqref{above:slice} gives
\[
 \|V_{jk}h\|_q\lesssim(2^n\lambda_j)^{-1/q}\|h\|_q.
\]
For $j\ge k$ we have $R=2^jr\ge2^{j-k}$, so by \eqref{above:local},
\[
 \|V_{jk}h\|_\infty
 \lesssim\bigl(2^{-j\beta}+2^{-(j-k)(\beta+1)}\bigr)^{1/q}\|h\|_\infty
 \lesssim2^{-\beta(j-k)/q}\|h\|_\infty.
\]
For $j<k$ we have $R<2^{1+j-k}\le1$. By Bernstein's inequality
in each coordinate, for $y,z\in Q$,
\[
 |S_jh(y)-S_jh(z)|
 \lesssim(R^{\beta+1}+R^{\beta+m})\|S_jh\|_\infty
 \lesssim2^{-(k-j)(\beta+1)}\|h\|_\infty.
\]
Thus $\|V_{jk}h\|_\infty\lesssim2^{-\beta|j-k|/q}\|h\|_\infty$.
Marcinkiewicz interpolation gives
\[
 \lambda_j^{1/p}\|V_{jk}h\|_p
 \lesssim_p 2^{-n/p}2^{-\beta(1/q-1/p)|j-k|}\|h\|_p.
\]
Let $G=\sum_j\lambda_j^{1/p}|S_jf_j|$. By \eqref{above:slice},
$G\in L^p$ since the sum is finite. For $x\in Q$ and $r\in I_k$,
\[
 \begin{aligned}
 \frac1{|Q|}\int_Q|G(y)-G_Q|\,dy
 &\le\frac1{|Q|^2}\int_Q\int_Q|G(y)-G(z)|\,dy\,dz\\
 &\le\sum_j\lambda_j^{1/p}V_{jk}f_j(x).
 \end{aligned}
\]
Hence
\[
 G^\#(x)\le\sup_{k\ge0}\sum_j\lambda_j^{1/p}V_{jk}f_j(x).
\]
By the Fefferman--Stein inequality and Young's inequality on $\mathbb Z$,
\[
 \begin{aligned}
 \|G\|_p
 &\lesssim_p\left(\sum_{k\ge0}
       \left(\sum_j\lambda_j^{1/p}\|V_{jk}f_j\|_p\right)^p\right)^{1/p}\\
 &\lesssim_p 2^{-n/p}
     \left(\sum_j\|f_j\|_p^p\right)^{1/p}.
 \end{aligned}
\]
This proves \eqref{above:sum}.

Finally, let
\[
 \widehat{\Pi_{jn}f}(\xi)=\chi_{\rm ann}(2^{-n}\eta_j(\xi))\widehat f(\xi),
\]
where $\chi_{\rm ann}\in C_c^\infty(\R^2\setminus\{0\})$ equals one on the
supports of all $\chi_n(2^n\cdot)$. Then $S_{jn}\Pi_{jn}=S_{jn}$.
For fixed $n$ these annuli have bounded
overlap in $j$, since the coordinates of $\eta_j(\xi)$ contract
by $2^{-(\beta+1)}$ and $2^{-(\beta+m)}$ as $j$ increases by one.
Plancherel's theorem gives $\sum_j\|\Pi_{jn}f\|_2^2\lesssim\|f\|_2^2$,
and the uniform $L^1$ bounds for the kernels give
$\sup_j\|\Pi_{jn}f\|_\infty\lesssim\|f\|_\infty$. Interpolation
on the product of Lebesgue and counting measure gives, uniformly in $n$,
\[
 \sum_j\|\Pi_{jn}f\|_r^r\lesssim_r\|f\|_r^r,\quad 2\le r<\infty.
\]
Taking $f_j=\Pi_{jn}f$ in \eqref{above:sum}, summing in $n$ and
adding the low frequencies, we obtain
\[
 \sup_{N\ge1}\left\|\sum_{j=1}^N T_jf\right\|_p
 \lesssim_p\|f\|_p.
\]
By \eqref{eq:dyadic-limit}, Fatou's lemma and Young's inequality
give $\|Tf\|_p\lesssim_p\|f\|_p$ for Schwartz functions. The result
follows by density.

\section{Estimates near cubic stationary points}\label{sec:fold}

We prove the $L^p$ bound for $2\le p<4$ and
$\alpha=\beta/6+\beta/(3p)$. We assume only $0<\alpha<\beta$
until the summation in Section~\ref{sec:interpolate}.

\subsection{The curve of cubic stationary points}

For $\Phi(s,\eta)=s^{-\beta}+\eta_1s+\eta_2s^m$, the unique solution
of $\Phi_s(v,\eta)=\Phi_{ss}(v,\eta)=0$ is
\begin{equation}\label{eq:stationary-curve}
 \eta=\Sigma(v)=
 \left(\frac{\beta(\beta+m)}{m-1}v^{-\beta-1},
       -\frac{\beta(\beta+1)}{m(m-1)}v^{-\beta-m}\right).
\end{equation}
Then $\Phi_{sss}(v,\Sigma(v))=-\beta(\beta+1)(\beta+m)v^{-\beta-3}$.
Since $\Sigma_1$ is strictly decreasing,
$\Sigma_2=\varphi\circ\Sigma_1$ with
$\varphi(u)=-cu^{(\beta+m)/(\beta+1)}$, $c>0$. Put
\[
 \rho(\eta)=\eta_2-\varphi(\eta_1).
\]
Fix a compact interval $I^*\subset(0,\infty)$ containing $I$
in its interior.
On $\Sigma_1(I^*)$ we have $-\varphi'\asymp-\varphi''\asymp1$.

Take $\kappa$ smooth, supported in the interior of $\Sigma_1(I^*)$
and equal to one near $\Sigma_1(\operatorname{supp}b)$. Extend
cutoffs containing $\kappa(\eta_1)$ by zero outside this interval.
Let $\chi\in C_c^\infty(\R)$ be even, equal to one on $[-1,1]$
and supported in $[-2,2]$. Fix $0<c_0<1/4$ sufficiently small
and take $\chi_{\rm low}$ in Section~\ref{sec:above} supported
away from $\operatorname{supp}(\kappa(\eta_1)\chi(\rho(\eta)/c_0^2))$.

For $n\ge0$, with $\eta=\eta_j(\xi)$ and $\chi_n$ as in
Section~\ref{sec:above}, put
\[
 \widehat{R_{j,n}f}(\xi)=\chi_n(\eta)
 \bigl(1-\kappa(\eta_1)\chi(\rho(\eta)/c_0^2)\bigr)
 \widehat{T_jf}(\xi).
\]
On this support, for $s\in\operatorname{supp}b$,
\[
 \left\{
 \begin{aligned}
 |\Phi_s|+|\Phi_{ss}|&\asymp1+|\eta|\asymp2^n,\\
 |\Phi_{sss}|&\lesssim2^n.
 \end{aligned}
 \right.
\]
The lower bound follows from \eqref{eq:stationary-curve} and
compactness for bounded $\eta$, and from
$\det(\Gamma',\Gamma'')=m(m-1)s^{m-2}\asymp1$ for large $\eta$.
On each sufficiently short interval meeting $\operatorname{supp}b$,
either $|\Phi_s|\gtrsim2^n$ or $|\Phi_{ss}|\gtrsim2^n$.
Integration by parts or the second derivative test, followed by
Plancherel, gives the $L^2$ bound. The cutoff kernels have uniformly
bounded $L^1$ norms, so \eqref{eq:dyadic} gives the $L^\infty$ bound.
\begin{equation}\label{eq:nonfold}
 \left\{
 \begin{aligned}
 \|R_{j,n}\|_{2\to2}&\lesssim\tau_j^{-\alpha}(\lambda_j2^n)^{-1/2},\\
 \|R_{j,n}\|_{\infty\to\infty}&\lesssim\tau_j^{-\alpha}.
 \end{aligned}
 \right.
\end{equation}

Let $D_{jn}=2^n\lambda_j^{-1/3}$ and
$K_j=\min\{n\ge0:D_{jn}\ge c_0\}$.
We omit the finitely many $j$ with $D_{j0}\ge c_0$, for which
$T_j$ is convolution with a finite measure.
For $0\le n\le K_j$ put $C_{j,-1}=0$ and
\[
 \left\{
 \begin{aligned}
 \widehat{C_{j,n}f}(\xi)
 &=\kappa(\eta_1)
 \chi\left(\frac{\rho(\eta)}{\min\{D_{jn},c_0\}^2}\right)
 \widehat{T_jf}(\xi),\\
 U_{j,n}&=C_{j,n}-C_{j,n-1}.
 \end{aligned}
 \right.
\]
Then
\[
 \widehat{T_jf}(\xi)
 =\chi_{\rm low}(\eta)\widehat{T_jf}(\xi)
 +\sum_{n\ge0}\widehat{R_{j,n}f}(\xi)
 +\widehat{C_{j,K_j}f}(\xi).
\]
Since $D_{j,K_j}/2<c_0\le D_{j,K_j}$,
\[
 \left\{
 \begin{aligned}
 \operatorname{supp}\widehat{C_{j,n}f}
 &\subset\{\xi:|\rho(\eta_j(\xi))|\le 2D_{jn}^2\},\\
 \operatorname{supp}\widehat{U_{j,n}f}
 &\subset\{\xi:D_{jn}^2/4\le|\rho(\eta_j(\xi))|\le2D_{jn}^2\}
 \text{ for }n>0.
 \end{aligned}
 \right.
\]

\subsection{Estimates for a single cap}\label{sec:single-cap}

Fix $j,n$ and write $\lambda=\lambda_j$, $D=D_{jn}$.
Take a smooth partition of unity in $\eta_1$ on $\operatorname{supp}\kappa$
with intervals of length $O(D)$, $D$-separated centers $\Sigma_1(v)$,
$v\in I^*$, and derivatives of order $k$ bounded by $C_kD^{-k}$.
We call the part of $C_{j,n}$ or $U_{j,n}$ in one such interval
a cap. Put $q(v)=mv^{m-1}$. Since
$\varphi'(\Sigma_1(v))=-1/q(v)$, Taylor's formula gives on the cap
\[
 \eta=\Sigma(v)+(D^2u-q(v)Dz,Dz),\ |u|+|z|\lesssim1.
\]
The linear terms in $Dz$ cancel in $\rho(\eta)$, so
$\rho(\eta)/D^2$ and the cap cutoff have uniformly bounded
derivatives of all orders in $u,z$. Set
\begin{equation}\label{eq:capscale}
 \left\{
 \begin{aligned}
 \Lambda&=\lambda D^3=2^{3n},
 &\delta&=(\lambda D^2)^{-1}=D/\Lambda,\\
 V&=\tau_j^{-\alpha}D,
 & B_v&=\delta E_j\begin{pmatrix}1&0\\q(v)&D\end{pmatrix}.
 \end{aligned}
 \right.
\end{equation}
For $\eta_j(\xi_v)=\Sigma(v)$ we have
$B_v^T(\xi-\xi_v)=-(u,z)/(2\pi)$. Thus the cap cutoff has kernel
\[
 e^{2\pi i x\cdot\xi_v}|\det B_v|^{-1}\Psi(B_v^{-1}x)
\]
with uniformly bounded Schwartz seminorms of $\Psi$.

\begin{lemma}\label{lem:cap}
The kernel of each cap of $C_{j,n}$ or $U_{j,n}$ has $L^1$ norm at most
$CV$. For $R\ge1$ its absolute integral outside
\[
 \{E_j\Gamma(s):s\in I^*,\ |s-v|\le CD\}+B_v[-R,R]^2
\]
is at most $C_NV R^{-N}$ for every $N>0$. Moreover,
\[
 \|U_{j,n}\|_{2\to2}\lesssim V\Lambda^{-1/2},
\]
and the same bound holds for each cap of $U_{j,n}$.
\end{lemma}

\begin{proof}
Since $\Sigma_2'\asymp1$ on $I^*$, integration of
\[
 \Phi_{ss}(s,\eta)=m(m-1)s^{m-2}\bigl(\eta_2-\Sigma_2(s)\bigr)
\]
gives $-\Phi_s(s,\Sigma(v))\asymp|s-v|^2$. On the cap,
\[
 \Phi_s(s,\eta)-\Phi_s(s,\Sigma(v))
 =D^2u+Dz(q(s)-q(v))=O(D^2+D|s-v|).
\]
Thus $|\Phi_s(s,\eta)|\asymp |s-v|^2$ for $|s-v|\ge CD/2$
with $C$ large. Split \eqref{eq:dyadic} using $\chi(2(s-v)/(CD))$.
The measure on the short arc has total variation $O(V)$, so
convolution with the cap cutoff kernel gives both kernel bounds
for this part.

In the remaining integral put $s=v+Dt$ and remove the translation
by $E_j\Gamma(v)$. The phase
\[
 P(t)=\lambda\bigl[s^{-\beta}+\eta\cdot(\Gamma(s)-\Gamma(v))\bigr]
\]
satisfies, for $|t|\ge C/2$ on the support,
\[
 |P'|\asymp\Lambda t^2,\ |P''|\lesssim\Lambda|t|,\ |P^{(k)}|\lesssim_k\Lambda\ (k\ge3).
\]
Since $\partial_uP=\Lambda t$ and
$\partial_zP=\lambda D(s^m-v^m-q(v)(s-v))$, for every integer $r\ge0$,
\[
 \left\{
 \begin{aligned}
 |\partial_t^r(1/P')|&\lesssim_r(\Lambda t^2)^{-1},\\
 |\partial_t^r\partial_u P|+|\partial_t^r\partial_z P|
 &\lesssim_r\Lambda t^2.
 \end{aligned}
 \right.
\]
After factoring out $V$, the rescaled amplitude has uniformly
bounded derivatives. Differentiating $k$ times in $u,z$ and
integrating by parts $M>k+N+1$ times in $t$ gives the bound
\[
 C_{k,M}V\int_{|t|\ge C/2}(\Lambda t^2)^{k-M}\,dt
 \lesssim_{k,N} V\Lambda^{-N}
\]
for each such derivative of the multiplier with phase $P$.
Fourier inversion therefore bounds the kernel of this part by
\[
 C_{L,N}\frac{V\Lambda^{-N}}{|\det B_v|}
 \bigl(1+|B_v^{-1}(x-E_j\Gamma(v))|\bigr)^{-L}
\]
for all $L,N>0$. This proves both kernel bounds since $\Lambda\ge1$.

For $n=0$ the $L^2$ bound follows from the $L^1$ kernel bounds
and bounded overlap of the caps. For $n>0$ and $c_0$ sufficiently
small, $s_*=\Sigma_2^{-1}(\eta_2)\in I^*$ on the support of $U_{j,n}$.
Since $\varphi(\Sigma_1(s_*))=\eta_2$ and $-\varphi'\asymp1$,
\[
 \left\{
 \begin{aligned}
 |\Phi_s(s_*,\eta)|&=|\eta_1-\Sigma_1(s_*)|
 \asymp|\rho(\eta)|\asymp D^2,\\
 |\Phi_{ss}(s,\eta)|&\asymp|s-s_*|.
 \end{aligned}
 \right.
\]
Thus $|\Phi_s|\gtrsim D^2$ for $|s-s_*|\le cD$ with $c$ small,
and $\Phi_s$ is monotone on either side of $s_*$. Elsewhere
$|\Phi_{ss}|\gtrsim D$. The first and second derivative tests give
\[
 \|U_{j,n}\|_{2\to2}\lesssim\tau_j^{-\alpha}
 \bigl((\lambda D^2)^{-1}+(\lambda D)^{-1/2}\bigr)
 \lesssim V\Lambda^{-1/2},
\]
also for each cap of $U_{j,n}$.
\end{proof}

\subsection{A reverse square-function estimate}

For $\widehat G_j$ supported where $|\xi_i|\asymp A2^{aj}$
in either fixed coordinate, Littlewood--Paley theory gives
\begin{equation}\label{eq:lp}
 \left\|\sum_jG_j\right\|_4^2
 \lesssim\left\|\sum_j|G_j|^2\right\|_2
\end{equation}
for fixed $a>0$, uniformly in $A>0$. Near the curve we have
$|\xi_1|\asymp2^{j(\beta+1)}$.

Let $\omega$ be real, smooth and even on $\R^2\setminus\{0\}$,
homogeneous of degree zero and supported in a cone of negative
slopes away from the axes. Take $\omega=1$ near the secant and
tangent directions of $\varphi$ over $\Sigma_1(I^*)$. Put
\[
 \widehat{P_jf}(\xi)=\omega(\eta_j(\xi))\widehat f(\xi),
 \ O_j=I-P_j.
\]
The cones have bounded overlap away from the origin since
$\eta_{j,2}/\eta_{j,1}=2^{-j(m-1)}\xi_2/\xi_1$.
For distinct $\eta,\eta'$ with first coordinates in $\Sigma_1(I^*)$,
\begin{equation}\label{eq:chord}
 1-\omega(\eta-\eta')\ne0
 \Longrightarrow
 |\eta_1-\eta'_1|\lesssim|\rho(\eta)-\rho(\eta')|.
\end{equation}
Indeed, if $\eta_1\ne\eta'_1$, the slope of $\eta-\eta'$ differs
from the secant slope by
$(\rho(\eta)-\rho(\eta'))/(\eta_1-\eta'_1)$.

\begin{lemma}\label{lem:reverse}
Let $j$ range over a finite set and choose $D=D(j)$ among the
radii $D_{jn}$. Suppose $g_{jv}\in L^4(\R^2)$ and
$\widehat g_{jv}$ is supported where $\eta_{j,1}\in\Sigma_1(I^*)$ and
\[
 |\eta_{j,1}-\Sigma_1(v)|\lesssim D,\ |\rho(\eta_j)|\lesssim D^2,
\]
with $D$-separated centers $\Sigma_1(v)$. Then
\begin{equation}\label{eq:reverse}
 \left\|\sum_{j,v}g_{jv}\right\|_4^2
 \lesssim\left\|\sum_{j,v}|g_{jv}|^2\right\|_2.
\end{equation}
\end{lemma}

\begin{proof}
By \eqref{eq:lp} it suffices to bound
$\|\sum_j|\sum_v g_{jv}|^2\|_2$. Each center has $O(1)$ neighbors
within $CD$, so
\[
 \sum_j\sum_{|\Sigma_1(v)-\Sigma_1(v')|\le CD}
 |g_{jv}g_{jv'}|\lesssim\sum_{j,v}|g_{jv}|^2.
\]

For the remaining pairs, suppose $\xi$ belongs to the Fourier
support of $g_{jv}\overline{g_{jv'}}$. Write $(a,b)=\eta_j(\xi)$.
The two normalized frequencies have first coordinates $u,u-a$
with
\[
 |a|\ge CD/2,\ |\varphi(u)-\varphi(u-a)-b|\lesssim D^2.
\]
For $C$ large, \eqref{eq:chord} implies $\omega(a,b)=1$, leaving
$O(1)$ choices of $j$. For each such $j$,
\[
 \frac{d}{du}\bigl(\varphi(u)-\varphi(u-a)\bigr)
 =a\int_0^1\varphi''(u-ta)\,dt.
\]
Since $-\varphi''\asymp1$, $u$ lies in an interval of length
$O(D^2/|a|)=O(D)$. Hence only $O(1)$ pairs of centers are possible.
By Plancherel and bounded overlap,
\begin{align*}
 \left\|\sum_j\sum_{|\Sigma_1(v)-\Sigma_1(v')|>CD}
 g_{jv}\overline{g_{jv'}}\right\|_2^2
 &\lesssim\sum_{j,v,v'}\|g_{jv}\overline{g_{jv'}}\|_2^2\\
 &=\sum_j\left\|\sum_v|g_{jv}|^2\right\|_2^2
 \le\left\|\sum_{j,v}|g_{jv}|^2\right\|_2^2.\qedhere
\end{align*}
\end{proof}

\subsection{Products of cap square functions}\label{sec:products}

Let $m_{j,n}$ be the multiplier of $U_{j,n}=\sum_v U_{j,n,v}$,
where $U_{j,n,v}$ is the cap at $\Sigma(v)$.
For $B=(j,n)$ write $D_B=D_{jn}$ and
\[
 \left\{
 \begin{aligned}
 a_B&=\lambda_j^{1/2}D_B=2^{j\beta/6+n},
 &e_B(h)&=\int_{\operatorname{supp}m_{j,n}}|\widehat h(\xi)|^2\,d\xi,\\
 g_{jnv}(h)&=\lambda_j^{1/4-\alpha/\beta}U_{j,n,v}h,
 &G_B(h)&=\sum_v|g_{jnv}(h)|^2.
 \end{aligned}
 \right.
\]
We also use $a_{jn},e_{jn},G_{jn}$ for $a_B,e_B,G_B$.
By bounded overlap in $\xi_1$ for $j$ and in $|\rho|$ for $n$,
\[
 \sum_B e_B(h)\lesssim\|h\|_2^2.
\]
Since $\lambda_j^{1/2-2\alpha/\beta}V^2=a_BD_B$ and
$a_BD_B/\Lambda=a_B^{-1}$, Lemma~\ref{lem:cap} and bounded
overlap of the $O(D_B^{-1})$ caps give
\begin{equation}\label{eq:cap-bounds}
 \left\{
 \begin{aligned}
 \|g_{jnv}(h)\|_\infty^2&\lesssim a_BD_B\|h\|_\infty^2,\\
 \|G_B(h)\|_\infty&\lesssim a_B\|h\|_\infty^2,\\
 \|G_B(h)\|_1&\lesssim a_B^{-1}e_B(h).
 \end{aligned}
 \right.
\end{equation}

\begin{lemma}\label{lem:cap-pair}
Let $B=(j,n)$, $C=(k,l)$ with $j\le k$, and let
$t=\bigl(a_C^{-2}+(a_B/a_C)^2 2^{-(k-j)}\bigr)^{1/2}$.
For $h,h'\in L^2\cap L^\infty$,
\begin{equation}\label{eq:cap-pair}
 \int G_B(h)G_C(h')
 \lesssim t^{1/2}\|h\|_\infty\|h'\|_\infty
          \bigl(e_B(h)e_C(h')\bigr)^{1/2}.
\end{equation}
For $h,h'\in L^4$,
\[
 \int G_B(h)G_C(h')
 \lesssim t^{1/2}\|h\|_4^2\|h'\|_4^2.
\]
\end{lemma}

\begin{proof}
Take $h,h'\in L^2\cap L^\infty$. Put $D=D_B$, $d=D_C$ and
$A=a_B^{-2}E_j$. Write $g_v=g_{jnv}(h)$ and $z=A^T\xi$.
For differences of two frequencies in the same cap,
\eqref{eq:capscale} gives
\[
 \xi\in\operatorname{supp}\widehat{|g_v|^2}
 \Longrightarrow
 |z_1+q(v)z_2|+D|z_2|\lesssim1.
\]
Since $q'\asymp|\Sigma_1'|\asymp1$, the $q(v)$ are $cD$-separated.
For $|z_2|\ge1$, the condition $|z_1+q(v)z_2|\lesssim1$ gives
$|q(v)+z_1/z_2|\lesssim|z_2|^{-1}$, leaving
$O(1+(D|z_2|)^{-1})$ choices of $v$.
For $|z_2|<1$ we use the bound $O(D^{-1})$ for the number of caps.
Thus on the union of these supports,
\[
 D\sum_v\mathbf1_{\operatorname{supp}\widehat{|g_v|^2}}(\xi)
 \lesssim D+\frac1{1+|z_2|}
 \lesssim\frac1{1+|z|},
\]
where $1+|z|\asymp1+|z_2|\lesssim D^{-1}$.

Let $Q_0=tA[-1,1]^2$ and $W=|Q_0|^{-1}\mathbf1_{Q_0}$.
For $t|z|\le c$ with $c>0$ small,
\[
 \operatorname{Re}\widehat W(\xi)
 =\frac14\int_{[-1,1]^2}\cos(2\pi t y\cdot z)\,dy
 \ge\frac12.
\]
For $t|z|>c$ we have $(1+|z|)^{-1}\lesssim t$. Hence
\[
 D\sum_v\mathbf1_{\operatorname{supp}\widehat{|g_v|^2}}(\xi)
 \lesssim\frac1{1+|z|}\lesssim|\widehat W(\xi)|^2+t.
\]
By Plancherel and Cauchy--Schwarz,
\begin{align*}
 \left(\int G_B(h)G_C(h')\right)^2
 &\le\left(\sum_v\|g_v\|_4^4\right)
  \sum_v\int_{\operatorname{supp}\widehat{|g_v|^2}}
                     |\widehat{G_C(h')}(\xi)|^2\,d\xi\\
 &\lesssim D^{-1}\left(\sum_v\|g_v\|_4^4\right)
 \left(\|W*G_C(h')\|_2^2+t\|G_C(h')\|_2^2\right).
\end{align*}

For any translate $Q$ of $Q_0$ we claim that
\begin{equation}\label{eq:local-density}
 \frac1{|Q|}\int_Q G_C(h')\lesssim a_Ct\|h'\|_\infty^2.
\end{equation}
By \eqref{eq:cap-bounds} it suffices to consider
$0<t\le c$ with $c>0$ sufficiently small.
For $U=3Q-E_k\Gamma(I^*)$, a covering of $(tA)^{-1}E_k\Gamma(I^*)$
by unit balls gives
\[
 \frac{|U|}{|Q|}
 \lesssim1+\|(tA)^{-1}E_k\|
 =1+\frac{a_B^2 2^{-(k-j)}}t
 \le\frac{1+a_B^2 2^{-(k-j)}}t=a_C^2t.
\]
Write $B_{klv}$ for the matrix $B_v$ in \eqref{eq:capscale}
at $(k,l)$. Then
\[
 \|(tA)^{-1}B_{klv}\|
 =a_C^{-2}\left\|(tA)^{-1}E_k
       \begin{pmatrix}1&0\\q(v)&d\end{pmatrix}\right\|
 \lesssim\frac{a_B^2}{a_C^2}\frac{2^{-(k-j)}}t\le t.
\]
Thus $x-E_k\Gamma(I^*)-B_{klv}[-R,R]^2\subset U$ for $x\in Q$
and $R=c/t\ge1$. By Lemma~\ref{lem:cap}
and \eqref{eq:cap-bounds},
\[
 \left\{
 \begin{aligned}
 \sup_{x\in Q}|g_{klv}(h'\mathbf1_{U^c})(x)|
 &\lesssim\lambda_k^{1/4}dR^{-1}\|h'\|_\infty,\\
 \frac1{|Q|}\int_Q G_C(h')
 &\lesssim\frac{\|G_C(h'\mathbf1_U)\|_1}{|Q|}
             +a_CR^{-2}\|h'\|_\infty^2\\
 &\lesssim\left(a_C^{-1}\frac{|U|}{|Q|}+a_CR^{-2}\right)
          \|h'\|_\infty^2
 \lesssim a_Ct\|h'\|_\infty^2.
 \end{aligned}
 \right.
\]

Since $\|h'\mathbf1_U\|_2^2\le |U|\|h'\|_\infty^2$,
\eqref{eq:local-density} holds for every $h'\in L^\infty$.
By \eqref{eq:cap-bounds} and \eqref{eq:local-density},
\[
 \left\{
 \begin{aligned}
 \|W*G_C(h')\|_1&=\|G_C(h')\|_1\lesssim a_C^{-1}e_C(h')\le a_C^{-1}\|h'\|_2^2,\\
 \|W*G_C(h')\|_\infty&\lesssim a_Ct\|h'\|_\infty^2.
 \end{aligned}
 \right.
\]
By Minkowski's inequality,
$h'\mapsto(W*G_C(h'))^{1/2}$ is sublinear.
Marcinkiewicz interpolation gives
\[
 \|(W*G_C(h'))^{1/2}\|_4
 \lesssim a_C^{-1/4}(a_Ct)^{1/4}\|h'\|_4=t^{1/4}\|h'\|_4.
\]
Similarly, \eqref{eq:cap-bounds} gives
$\|G_C(h')^{1/2}\|_4\lesssim\|h'\|_4$.
Using also $\|F\|_2^2\le\|F\|_1\|F\|_\infty$, we obtain
\[
 \|W*G_C(h')\|_2^2+t\|G_C(h')\|_2^2
 \lesssim t\min\{\|h'\|_\infty^2e_C(h'),\|h'\|_4^4\}.
\]
By \eqref{eq:cap-bounds} and interpolation on the product of
Lebesgue and counting measure,
\[
 \left\{
 \begin{aligned}
 \sum_v\|g_v\|_4^4
 &\le\sup_v\|g_v\|_\infty^2\|G_B(h)\|_1
 \lesssim D\|h\|_\infty^2e_B(h),\\
 \left(\sum_v\|g_v\|_4^4\right)^{1/4}
 &\lesssim (a_BD)^{1/4}a_B^{-1/4}\|h\|_4
 =D^{1/4}\|h\|_4.
 \end{aligned}
 \right.
\]
This proves both estimates on $L^2\cap L^\infty$. The second
extends to $L^4$ by density.
\end{proof}

\subsection{The $L^4$ estimate for a single layer}

\begin{proposition}\label{prop:layer-four}
Let $n\ge0$ and let $J$ be a finite set of indices $j$ with
$n\le K_j$. For $|\varepsilon_j|\le1$,
\begin{equation}\label{eq:layer-four}
 \left\|\sum_{j\in J}\varepsilon_j
 \lambda_j^{1/4-\alpha/\beta}U_{j,n}f\right\|_4
 \lesssim\|f\|_4
\end{equation}
uniformly in $n$ and $J$.
\end{proposition}

\begin{proof}
For $B=(j,n)$, $C=(k,n)$ and $j\le k$,
\[
 t^2=2^{-k\beta/3-2n}+2^{-(1+\beta/3)(k-j)}
 \lesssim 2^{-\beta(k-j)/3}.
\]
By Lemma~\ref{lem:cap-pair},
\begin{equation}\label{eq:layer-pair}
 \int G_B(h)G_C(h')
 \lesssim 2^{-\beta(k-j)/12}\|h\|_4^2\|h'\|_4^2.
\end{equation}

Take $\chi_{\rm ann}$ in Section~\ref{sec:above} equal to one
also on $\{\eta:\eta_1\in\operatorname{supp}\kappa,\,
|\rho(\eta)|\le2c_0^2\}$.
Then $U_{j,n,v}\Pi_{j0}=U_{j,n,v}$ and
$\sum_j\|\Pi_{j0}f\|_4^4\lesssim\|f\|_4^4$.
By \eqref{eq:reverse} and \eqref{eq:layer-pair},
\begin{align*}
 \left\|\sum_{j\in J}\varepsilon_j
      \lambda_j^{1/4-\alpha/\beta}U_{j,n}f\right\|_4^4
 &\lesssim \left\|\sum_{j\in J}G_{jn}(\Pi_{j0}f)\right\|_2^2\\
 &\lesssim \sum_{j,k\in J}2^{-\beta|j-k|/12}
       \|\Pi_{j0}f\|_4^2\|\Pi_{k0}f\|_4^2\\
 &\lesssim \sum_j\|\Pi_{j0}f\|_4^4
 \lesssim\|f\|_4^4.\qedhere
\end{align*}
\end{proof}

\subsection{Interpolation and summation}\label{sec:interpolate}

For $J$ as in Proposition~\ref{prop:layer-four} and
$0\le\operatorname{Re}z\le1$, consider
\[
 \sum_{j\in J}\lambda_j^{1/3-z/12-\alpha/\beta}U_{j,n}.
\]
On $\operatorname{Re}z=0$, Lemma~\ref{lem:cap} and bounded overlap
in $\xi_1$ give
\[
 \left\|\sum_{j\in J}\lambda_j^{1/3-z/12-\alpha/\beta}U_{j,n}
 \right\|_{2\to2}
 \lesssim\sup_{j\in J}\lambda_j^{1/3}D_{jn}2^{-3n/2}
 =2^{-n/2}.
\]
For $z=1+it$ use \eqref{eq:layer-four} with
$\varepsilon_j=\lambda_j^{-it/12}$. Complex interpolation at
$\theta=2-4/p$ gives, for $2\le p<4$,
\begin{equation}\label{eq:layer-p}
 \left\|\sum_{j\in J}
       \lambda_j^{1/6+1/(3p)-\alpha/\beta}U_{j,n}\right\|_{p\to p}
 \lesssim_p 2^{-n(2/p-1/2)}.
\end{equation}

Let $\alpha=\beta/6+\beta/(3p)$. For any finite
$J\subset\{j:D_{j0}<c_0\}$, \eqref{eq:layer-p} gives
\[
 \begin{aligned}
 \left\|\sum_{j\in J}C_{j,K_j}\right\|_{p\to p}
 &\le\sum_{n\ge0}
 \left\|\sum_{\substack{j\in J\\n\le K_j}}U_{j,n}\right\|_{p\to p}\\
 &\lesssim_p\sum_{n\ge0}2^{-n(2/p-1/2)}\lesssim_p1.
 \end{aligned}
\]
By interpolation in \eqref{eq:nonfold},
\[
 \|R_{j,n}\|_{p\to p}
 \lesssim 2^{-n/p}\tau_j^{\beta/p-\alpha}
 =2^{-n/p}\tau_j^{\beta(4-p)/(6p)}.
\]
The low frequency bound in Section~\ref{sec:above} is
$O(\tau_j^{2\beta/p-\alpha})$. Thus
\[
 \sup_{N\ge1}\left\|\sum_{j=1}^N T_j f\right\|_p\lesssim_p\|f\|_p.
\]
By \eqref{eq:dyadic-limit}, Fatou's lemma and density give the
$L^p$ bound for $T$. The full interval follows from
\eqref{eq:adjoint} and interpolation.

\begin{corollary}\label{prop:single-scale}
For $0<\alpha<\beta$, $2\le p<4$ and $j\ge1$,
\[
 \|\tau_j^\alpha T_j\|_{p\to p}
 \lesssim_p\lambda_j^{-(1/6+1/(3p))}.
\]
\end{corollary}

\begin{proof}
Taking $J=\{j\}$ in \eqref{eq:layer-p} gives
\[
 \|\tau_j^\alpha C_{j,K_j}\|_{p\to p}
 \lesssim_p\lambda_j^{-(1/6+1/(3p))}
             \sum_{n=0}^{K_j}2^{-n(2/p-1/2)}.
\]
By \eqref{eq:nonfold} and the low frequency bound, the remaining
terms are $O_p(\lambda_j^{-1/p})$. For the finitely many omitted
scales we use \eqref{eq:dyadic}.
\end{proof}

\section{The critical case $\beta=4\alpha$}\label{sec:corner}

Let $\beta=4\alpha$. For $f\in L^2\cap L^\infty$ we prove
\begin{equation}\label{eq:corner-test}
 \|Tf\|_4^4\lesssim\|f\|_\infty^2\|f\|_2^2.
\end{equation}
We first take finite sums over $j$ and assume $\|f\|_\infty\le1$.

For fixed $n$, split $R_{j,n}$ by a smooth partition of unity in
$\eta/|\eta|$ subordinate to $|\eta_i|>|\eta|/2$, $i=1,2$.
For either $i$, let $\sigma_i$ be the corresponding cutoff,
homogeneous of degree zero. Put
\[
 \widehat g_j(\xi)
 =\sigma_i(\eta_j(\xi))\widehat{R_{j,n}f}(\xi)
 =(\sigma_i\chi_{\rm ann})(2^{-n}\eta_j(\xi))\widehat{R_{j,n}f}(\xi).
\]
Then
\[
 \left\|\mathcal F^{-1}
 [(\sigma_i\chi_{\rm ann})(2^{-n}\eta_j(\cdot))]\right\|_1
 =\left\|\mathcal F^{-1}[\sigma_i\chi_{\rm ann}]\right\|_1\lesssim1.
\]
By \eqref{eq:nonfold} and bounded overlap of the bands
$|\eta_{j,i}(\xi)|\asymp2^n$ in $j$,
\[
 \left\{
 \begin{aligned}
 \|g_j\|_\infty&\lesssim\lambda_j^{1/4},\\
 \sum_j\lambda_j^{1/2}\|g_j\|_2^2&\lesssim 2^{-n}\|f\|_2^2.
 \end{aligned}
 \right.
\]
By \eqref{eq:lp},
\[
 \left\|\sum_jg_j\right\|_4^4
 \lesssim\int\Big(\sum_j|g_j|^2\Big)^2
 \lesssim\sum_k\|g_k\|_2^2\sum_{j\le k}\lambda_j^{1/2}
 \lesssim 2^{-n}\|f\|_2^2.
\]
The fourth roots are summable in $n$. The low frequency bound
at $r=4$ is $O(\lambda_j^{-1/4})$, and $\|f\|_4^4\le\|f\|_2^2$.

With the notation of Section~\ref{sec:products}, write
$g_{jnv}=g_{jnv}(f)$, $G_B=G_B(f)$ and $e_B=e_B(f)$. Then
\[
 \left\{
 \begin{aligned}
 c_{jn}&=C_{j,n}f,\quad c_{j,-1}=0,\\
 u_{jn}&=c_{jn}-c_{j,n-1}=\sum_v g_{jnv},\\
 F_j&=c_{j,K_j}=\sum_{n=0}^{K_j}u_{jn}.
 \end{aligned}
 \right.
\]
By \eqref{eq:lp} it remains to prove
\[
 \left\|\sum_j|F_j|^2\right\|_2\lesssim\|f\|_2.
\]

Fix $j$ and let $\zeta\in C_c^\infty((-1,1))$ satisfy
$\sum_{\mu\in\mathbb Z}\zeta(s-\mu)=1$. For $w>0$ put
\[
 \widehat{Q_\mu^w h}(\xi)
 =\zeta\bigl(\eta_{j,1}(\xi)/w-\mu\bigr)\widehat h(\xi).
\]
For every $w>0$, Plancherel, bounded overlap and
\eqref{eq:cap-bounds} give
\begin{equation}\label{eq:cap-energy}
 \|u_{jn}\|_2^2+\sum_v\|g_{jnv}\|_2^2+
 \sum_\mu\|Q_\mu^w u_{jn}\|_2^2\lesssim a_{jn}^{-1}e_{jn}.
\end{equation}
For $w\lesssim D_{jn}$ each interval meets $O(1)$ caps.
Since the one-dimensional kernels of $Q_\mu^w$ have uniformly
bounded $L^1$ norms, Lemma~\ref{lem:cap} gives
\[
 \|Q_\mu^w c_{jn}\|_\infty+\|Q_\mu^w u_{jn}\|_\infty
 \lesssim\lambda_j^{1/4}D_{jn}.
\]

\subsection{The $L^4$ estimate at a fixed scale}

\begin{proposition}\label{prop:moment}
If $f\in L^2\cap L^\infty$ and $\|f\|_\infty\le1$, then
\[
 \|F_j\|_4^4\lesssim\sum_n e_{jn}
\]
uniformly in $j$.
\end{proposition}

\begin{proof}
Fix $j$ and write $\lambda=\lambda_j$, $K=K_j$ and $D_n=D_{jn}$.
Let $0<w\le H/8$ and suppose the intervals
$w[\mu-1,\mu+1]$ and $w[\nu-1,\nu+1]$ are at distance
comparable to $H$. Write
\[
 \left\{
 \begin{aligned}
 A_l&=Q_\mu^w c_{jl}, & B_l&=Q_\nu^w c_{jl},\\
 u_n&=Q_\mu^w u_{jn}, & v_n&=Q_\nu^w u_{jn}.
 \end{aligned}
 \right.
\]
Then $A_{-1}=B_{-1}=0$. Put
\[
 e_n=e_n(\mu,\nu)=
 \int_{\substack{\xi\in\operatorname{supp}m_{j,n}\\
  \operatorname{dist}(\eta_{j,1}(\xi)/w,\{\mu,\nu\})\le1}}
 |\widehat f(\xi)|^2\,d\xi.
\]
For $d=D_l\le D=D_n\le H/2$ we claim that
\begin{equation}\label{eq:corner-window-pair}
 \|u_n B_l\|_2^2+\|A_l v_n\|_2^2
 \lesssim \left(\frac{Hd}{D}+D\right)e_n.
\end{equation}
Decompose $u_n$ into $D$-caps and $B_l$ into $d$-caps.
For a fixed sum $(z_1,z_2)$ of two normalized frequencies,
their first coordinates $t,z_1-t$ satisfy
\[
 \left\{
 \begin{aligned}
 |\varphi(t)+\varphi(z_1-t)-z_2|&\lesssim D^2,\\
 |\varphi'(t)-\varphi'(z_1-t)|&\gtrsim H.
 \end{aligned}
 \right.
\]
Since $-\varphi''\asymp1$ and $t-(z_1-t)$ has fixed sign,
$t$ lies in an interval of length $O(D^2/H)$. Hence at most
$O(1)$ $D$-caps and $O(1+D^2/(Hd))$ $d$-caps contribute to
this sum. There are $O(1+w/d)=O(H/d)$ $d$-caps in $B_l$,
each of $L^\infty$ norm $O(\lambda^{1/4}d)$.
By Lemma~\ref{lem:cap}, Plancherel and bounded overlap of the
$D$-caps,
\[
 \begin{aligned}
 \sum_v\|Q_\mu^w g_{jnv}\|_2^2
 &\lesssim a_{jn}^{-1}
 \int_{\substack{\xi\in\operatorname{supp}m_{j,n}\\
 |\eta_{j,1}(\xi)/w-\mu|\le1}}
 |\widehat f(\xi)|^2\,d\xi\\
 &\le \lambda^{-1/2}D^{-1}e_n.
 \end{aligned}
\]
Consequently,
\[
 \begin{aligned}
 \|u_n B_l\|_2^2
 &\lesssim \left(1+\frac{D^2}{Hd}\right)\frac Hd\,
       \lambda^{1/2}d^2\sum_v\|Q_\mu^w g_{jnv}\|_2^2\\
 &\lesssim \left(\frac{Hd}{D}+D\right)e_n.
 \end{aligned}
\]
Interchanging $\mu$ and $\nu$ proves \eqref{eq:corner-window-pair}.

For $D_N\le H/2$ set $X=\max_{0\le k\le N}\|A_kB_k\|_2$,
$E=\sum_{n=0}^N e_n$ and
\[
 I_{n,l}=\int_{\R^2}
 (u_n\overline{A_l}|B_l|^2+v_n\overline{B_l}|A_l|^2)\,dx.
\]
Since $A_nB_n-A_{n-1}B_{n-1}=u_nB_n+A_{n-1}v_n$,
\eqref{eq:corner-window-pair} gives
\[
 \left\{
 \begin{aligned}
 \|A_nB_n-A_{n-1}B_{n-1}\|_2^2&\lesssim He_n,\\
 |\langle u_nv_n,A_{n-1}B_{n-1}\rangle|
 &\le \|u_nB_{n-1}\|_2\|A_{n-1}v_n\|_2\lesssim He_n.
 \end{aligned}
 \right.
\]
Thus
\[
 \|A_nB_n\|_2^2-\|A_{n-1}B_{n-1}\|_2^2
 =2\operatorname{Re} I_{n,n-1}+O(He_n).
\]
Let $L=\max(\{-1\}\cup\{0\le l<n:D_l\le D_n^2/H\})$.
By \eqref{eq:corner-window-pair},
\[
 \left\{
 \begin{aligned}
 I_{n,n-1}&=I_{n,L}+\sum_{L<l<n}(I_{n,l}-I_{n,l-1}),\\
 |I_{n,L}|&\le X\bigl(\|u_nB_L\|_2+\|A_Lv_n\|_2\bigr)
 \lesssim X\sqrt{D_ne_n}.
 \end{aligned}
 \right.
\]
For $L<l<n$ use
\[
 \overline{A_l}|B_l|^2-\overline{A_{l-1}}|B_{l-1}|^2
 =\overline{u_l}|B_l|^2+
 \overline{A_{l-1}}(v_l\overline{B_l}+B_{l-1}\overline{v_l})
\]
and the same identity with $(A,u)$ and $(B,v)$ interchanged.
For instance,
\[
 \left|\int u_n\overline{A_{l-1}}B_{l-1}\overline{v_l}\right|
 \le\|u_nB_{l-1}\|_2\|A_{l-1}v_l\|_2.
\]
Pairing factors from opposite intervals in each term gives, by
\eqref{eq:corner-window-pair},
\[
 \begin{aligned}
 |I_{n,l}-I_{n,l-1}|
 &\lesssim\left[\left(\frac{HD_l}{D_n}+D_n\right)
                  (H+D_l)e_ne_l\right]^{1/2}\\
 &\lesssim H2^{-(n-l)/2}\sqrt{e_ne_l},
 \end{aligned}
\]
since $D_l>D_n^2/H$. Hence
\[
 \begin{aligned}
 X^2&\lesssim HE+X\sum_{n\le N}\sqrt{D_ne_n}
       +H\sum_{r=1}^N2^{-r/2}\sum_{n=r}^N\sqrt{e_ne_{n-r}}\\
 &\lesssim HE+X\sqrt{HE}.
 \end{aligned}
\]
It follows that $X^2\lesssim HE$.
For fixed $y\in\R^2$, replace $(A_l,u_l)$ and $(B_l,v_l)$ by
$(A_l,u_l)(\cdot-y)$ and $(B_l,v_l)(\cdot+y)$, respectively.
The Fourier supports and the $L^2$ and $L^\infty$ norms of
the individual caps are unchanged. Thus the preceding argument
gives
\[
 \sup_{y\in\R^2}\|A_N(\cdot-y)B_N(\cdot+y)\|_2^2
 \lesssim H\sum_{l=0}^N e_l(\mu,\nu).
\]

Fix $M\ge16$ with $Mc_0\ge\operatorname{diam}(\operatorname{supp}\kappa)$.
For $y_n=(2\pi\tau_j/(\lambda MD_n),0)$ put
\[
 \mathcal B_n(g,h)(x)=
 \int_\R\widehat\chi(t)g(x-ty_n)h(x+ty_n)\,dt.
\]
By Fourier inversion its multiplier is
$\chi((\eta_{j,1}(\xi)-\eta_{j,1}(\xi'))/(MD_n))$.
Since $\chi$ is even and $D_K\ge c_0$,
\begin{equation}\label{eq:corner-horizontal}
 \begin{aligned}
 F_j^2=\mathcal B_K(F_j,F_j)
 &=\sum_{n=0}^K\mathcal B_n(u_{jn},c_{jn}+c_{j,n-1})\\
 &{}+\sum_{n=0}^{K-1}(\mathcal B_{n+1}-\mathcal B_n)(c_{jn},c_{jn}).
 \end{aligned}
\end{equation}
For $\mathcal B_{n+1}-\mathcal B_n$ the weight is
$2\widehat\chi(2t)-\widehat\chi(t)$ and the multiplier is supported in
\[
 MD_n\le|\eta_{j,1}(\xi)-\eta_{j,1}(\xi')|\le4MD_n.
\]
In both sums decompose the factors by $Q_\mu=Q_\mu^{D_n}$.
For each contributing pair $Q_\mu g,Q_\nu h$,
\[
 \left\{
 \begin{aligned}
 |\eta_{j,1}(\xi+\xi')/D_n-\mu-\nu|&\le2,\\
 |\mu-\nu|&\in
 \begin{cases}
 [0,2M+2] &\text{in the first sum},\\
 [M-2,4M+2] &\text{in the second}.
 \end{cases}
 \end{aligned}
 \right.
\]
For fixed $\xi+\xi'$ there are $O_M(1)$ pairs $(\mu,\nu)$.
By Plancherel, Minkowski's inequality and the bounds for $Q_\mu^w$,
\[
 \|\mathcal B_n(u_{jn},c_{jn}+c_{j,n-1})\|_2^2
 \lesssim \lambda^{1/2}D_n^2\sum_\mu\|Q_\mu u_{jn}\|_2^2
 \lesssim D_ne_{jn}.
\]
For the second sum take $H=MD_n$, $w=D_n$ and $N=n$.
The distance between the two intervals is
$(|\mu-\nu|-2)D_n\asymp H$. By bounded overlap,
\[
 \sum_{M-2\le|\mu-\nu|\le4M+2}e_l(\mu,\nu)
 \lesssim_M e_{jl}.
\]
Thus the translated estimate gives
\[
 \begin{aligned}
 \|(\mathcal B_{n+1}-\mathcal B_n)(c_{jn},c_{jn})\|_2^2
 &\lesssim H\sum_{M-2\le|\mu-\nu|\le4M+2}\sum_{l=0}^n e_l(\mu,\nu)\\
 &\lesssim D_n\sum_{l=0}^n e_{jl}.
 \end{aligned}
\]
It follows from \eqref{eq:corner-horizontal} that
\[
 \|F_j^2\|_2\lesssim
 \sum_{n=0}^K\sqrt{D_n}\left(\sum_{l=0}^n e_{jl}\right)^{1/2}
 \lesssim\left(\sum_{n=0}^K e_{jn}\right)^{1/2}.\qedhere
\]
\end{proof}

\subsection{Summation of the cap square functions}\label{sec:cap-squares}

\begin{proposition}\label{prop:capsquare}
If $f\in L^2\cap L^\infty$ and $\|f\|_\infty\le1$, then
\[
 \left\|\sum_{j,n}G_{jn}\right\|_2\lesssim\|f\|_2.
\]
\end{proposition}

\begin{proof}
Let $B=(j,n)$ and $C=(k,l)$ with $j\le k$.
By \eqref{eq:cap-bounds} and \eqref{eq:cap-pair} with $h=h'=f$,
\[
 \left\{
 \begin{aligned}
 \int G_BG_C&\lesssim
 \min\left\{\frac{a_C}{a_B}e_B,\frac{a_B}{a_C}e_C\right\}
 \le 2^{-|n-l-\beta(k-j)/6|}(e_B+e_C),\\
 \int G_BG_C&\lesssim
 \left(a_C^{-2}+\frac{a_B^2}{a_C^2}2^{-(k-j)}\right)^{1/4}
 (e_Be_C)^{1/2}.
 \end{aligned}
 \right.
\]
Since $a_C\ge2^{k\beta/6}$ and $a_B/a_C=2^{n-l-\beta(k-j)/6}$,
the geometric mean gives
\begin{equation}\label{eq:cap-square-pair}
 \begin{aligned}
 \int G_BG_C
 &\lesssim 2^{-|n-l-\beta(k-j)/6|/2}
 \left(a_C^{-1/4}+(a_B/a_C)^{1/4}2^{-(k-j)/8}\right)(e_B+e_C)\\
 &\lesssim 2^{-c(k-j)}2^{-|n-l-\beta(k-j)/6|/4}(e_B+e_C),
 \end{aligned}
\end{equation}
where $c=\min\{\beta/24,1/8\}$. Thus
\begin{align*}
 \int\left(\sum_B G_B\right)^2
 &\le 2\sum_{j\le k}\sum_{n,l}\int G_BG_C\\
 &\lesssim\sum_{j\le k}2^{-c(k-j)}
       \left(\sum_n e_{jn}+\sum_l e_{kl}\right)
 \lesssim\sum_B e_B\lesssim\|f\|_2^2.\qedhere
\end{align*}
\end{proof}

\subsection{Summation over layers and scales}\label{sec:reconstruction}

By Plancherel, bounded overlap of the cones and
Proposition~\ref{prop:moment},
\[
 \left\|\sum_j P_j(|F_j|^2)\right\|_2^2
 \lesssim\sum_j\|F_j\|_4^4
 \lesssim\sum_{j,n}e_{jn}\lesssim\|f\|_2^2.
\]
Since $\omega$ is real and even,
\[
 O_j(|F_j|^2)=
 O_j\left(\sum_{|n-l|\le1}u_{jn}\overline{u_{jl}}\right)
 +2\operatorname{Re}\sum_{n-l\ge2}O_j(u_{jn}\overline{u_{jl}}).
\]

For $|n-l|\le1$ we have $D_{jl}\asymp D_{jn}$. By \eqref{eq:chord},
\[
 \left\{
 \begin{aligned}
 O_j\left(\sum_{|n-l|\le1}u_{jn}\overline{u_{jl}}\right)&=O_jB_j,\\
 B_j&=\sum_{\substack{|n-l|\le1\\
 |\Sigma_1(v)-\Sigma_1(v')|\le CD_{jn}}}
 g_{jnv}\overline{g_{jlv'}}.
 \end{aligned}
 \right.
\]
Each cap occurs in $O(1)$ products, so $|B_j|\lesssim\sum_n G_{jn}$.
By $O_j=I-P_j$ and Proposition~\ref{prop:capsquare},
\[
 \left\|\sum_j O_jB_j\right\|_2^2
 \lesssim\left\|\sum_j B_j\right\|_2^2+\sum_j\|B_j\|_2^2
 \lesssim\left\|\sum_{j,n}G_{jn}\right\|_2^2
 \lesssim\|f\|_2^2.
\]

Suppose $n-l\ge2$. Put $B=(j,n)$, $D=D_B$ and $d=D_{jl}\le D/4$.
For $h=u_{jl}$ or $c_{jl}$, the normalized frequencies $\eta,\eta'$
of $u_{jn},h$ satisfy
\[
 |\rho(\eta')|\le2d^2\le D^2/8<D^2/4\le|\rho(\eta)|\le2D^2.
\]
For $z=\eta-\eta'$ with $1-\omega(z)\ne0$, \eqref{eq:chord} gives
\[
 D^2\asymp|\rho(\eta)-\rho(\eta')|
 \lesssim |z|\lesssim |z_1|+|\rho(\eta)-\rho(\eta')|
 \lesssim D^2.
\]
Hence
\begin{equation}\label{eq:recon-annulus}
 \operatorname{supp}\widehat{O_j(u_{jn}\overline h)}
 \subset\mathcal A_B
 =\{\xi:cD^2\le|\eta_j(\xi)|\le CD^2\}.
\end{equation}
Choose $\psi\in C_c^\infty(\R^2\setminus\{0\})$ such that
$\psi=1-\omega$ on $c\le|z|\le C$ and $\psi=0$ wherever $\omega=1$.
By \eqref{eq:recon-annulus} and the homogeneity of $\omega$,
\[
 \left\{
 \begin{aligned}
 \widehat{O_j(u_{jn}\overline h)}(\xi)
 &=\psi(\eta_j(\xi)/D^2)\widehat{u_{jn}\overline h}(\xi),\\
 \|\mathcal F^{-1}[\psi(\eta_j(\cdot)/D^2)]\|_1&=\|\check\psi\|_1.
 \end{aligned}
 \right.
\]

Let $D^2\le w\le D$ and $d\asymp w$. Each contributing pair
$(\mu,\nu)$ satisfies
\[
 |\mu-\nu|\le 2+\frac{|\eta_1-\eta'_1|}{w}
 \lesssim1+\frac{D^2}{w}\lesssim1.
\]
Hence
\begin{equation}\label{eq:recon-neighbours}
 \widehat{O_j(u_{jn}\overline h)}(\xi)
 =\psi(\eta_j(\xi)/D^2)
 \sum_{|\mu-\nu|\le C_1}
 \widehat{(Q_\mu^w u_{jn})\overline{Q_\nu^w h}}(\xi).
\end{equation}
Since $\eta_1,\eta'_1\in\operatorname{supp}\kappa$,
only $O(w^{-1})$ pairs contribute. By Cauchy--Schwarz and
the bounds for $Q_\mu^w$,
\[
 \left\{
 \begin{aligned}
 \|O_j(u_{jn}\overline h)\|_\infty
 &\lesssim w^{-1}\sup_\mu\|Q_\mu^w u_{jn}\|_\infty
                    \sup_\nu\|Q_\nu^w h\|_\infty
 \lesssim\lambda_j^{1/2}D=a_B,\\
 \|O_j(u_{jn}\overline h)\|_2^2
 &\lesssim w^{-1}\sup_\nu\|Q_\nu^w h\|_\infty^2
           \sum_\mu\|Q_\mu^w u_{jn}\|_2^2
 \lesssim\lambda_j^{1/2}w a_B^{-1}e_B=\frac wD e_B.
 \end{aligned}
 \right.
\]

\emph{The case $d\le D^2$.}
Put
\[
 S_B=\sum_{l:\,D_{jl}\le D^2}O_j(u_{jn}\overline{u_{jl}}).
\]
If the sum is nonempty, let $L=\max\{l:D_{jl}\le D^2\}$.
Since $D<2c_0<1/2$, we have $L\le n-2$ and
\[
 D^2/2<D_{j,L}\le D^2<D/2.
\]
Taking $w=D^2$ in the $L^2$ bound following
\eqref{eq:recon-neighbours} gives
\[
 \|S_B\|_2^2=\|O_j(u_{jn}\overline{c_{j,L}})\|_2^2
 \lesssim D_B e_B.
\]
For $\xi\ne0$, $|\eta_{j+1}(\xi)|\le2^{-(\beta+1)}|\eta_j(\xi)|$.
Thus, by \eqref{eq:recon-annulus} and the dyadic spacing of $D_{jn}$,
\[
 \sum_B D_B\mathbf1_{\mathcal A_B}(\xi)
 \lesssim\sum_{j:\,|\eta_j(\xi)|\le C}|\eta_j(\xi)|^{1/2}
 \lesssim1.
\]
Cauchy--Schwarz and Plancherel yield
\[
 \left\|\sum_B S_B\right\|_2^2
 \lesssim\sum_B D_B^{-1}\|S_B\|_2^2
 \lesssim\sum_B e_B\lesssim\|f\|_2^2.
\]

\emph{The case $d>D^2$.}
Fix $r=n-l\ge2$. For $n\ge r$ and $2^{-r}D>D^2$, let
$Y_B=O_j(u_{jn}\overline{u_{j,n-r}})$. The bounds following
\eqref{eq:recon-neighbours} with $w=d=2^{-r}D$, the $L^1$ kernel
bound and \eqref{eq:cap-energy} give
\begin{equation}\label{eq:three-bounds}
 \left\{
 \begin{aligned}
 \|Y_B\|_\infty&\lesssim a_B,\\
 \|Y_B\|_1&\lesssim\|u_{jn}\|_2\|u_{j,n-r}\|_2
 \lesssim 2^{r/2}a_B^{-1}(e_Be_{j,n-r})^{1/2},\\
 \|Y_B\|_2^2&\lesssim 2^{-r}e_B.
 \end{aligned}
 \right.
\end{equation}
Put $Y_B=0$ for all other indices and $Z_j=\sum_nY_{(j,n)}$.
For fixed $j$ the annuli $\mathcal A_{(j,n)}$ have bounded overlap in
$n$ by \eqref{eq:recon-annulus}. By Plancherel and \eqref{eq:three-bounds},
for every integer $s\ge0$,
\[
 \sum_j|\langle Z_j,Z_{j+s}\rangle|
 \le\sum_j\|Z_j\|_2^2
 \lesssim\sum_B\|Y_B\|_2^2
 \lesssim2^{-r}\sum_B e_B.
\]
For $B=(j,n)$ and $C=(j+s,l')$, $\langle Y_B,Y_C\rangle=0$
unless $\mathcal A_B\cap\mathcal A_C\ne\emptyset$. On the intersection,
\[
 a_C^2\asymp|E_{j+s}\xi|\le2^{-s}|E_j\xi|\asymp2^{-s}a_B^2.
\]
Since $a_C=2^{(j+s)\beta/6+l'}$, \eqref{eq:three-bounds} gives
\[
 \sum_{l':\,\mathcal A_B\cap\mathcal A_C\ne\emptyset}
 \|Y_C\|_\infty
 \lesssim\sum_{l':\,a_C\lesssim 2^{-s/2}a_B}a_C
 \lesssim2^{-s/2}a_B.
\]
Hence
\[
 \begin{aligned}
 \sum_j|\langle Z_j,Z_{j+s}\rangle|
 &\le\sum_B\|Y_B\|_1
 \sum_{l':\,\mathcal A_B\cap\mathcal A_C\ne\emptyset}
 \|Y_C\|_\infty\\
 &\lesssim2^{-s/2}\sum_B a_B\|Y_B\|_1\\
 &\lesssim2^{(r-s)/2}\sum_j\sum_{n=r}^{K_j}
                    (e_{jn}e_{j,n-r})^{1/2}\\
 &\lesssim2^{(r-s)/2}\sum_B e_B.
 \end{aligned}
\]
Consequently,
\[
 \begin{aligned}
 \left\|\sum_B Y_B\right\|_2^2
 &\le2\sum_{s\ge0}\sum_j|\langle Z_j,Z_{j+s}\rangle|\\
 &\lesssim\sum_{s\ge0}\min\{2^{-r},2^{(r-s)/2}\}\sum_B e_B\\
 &\lesssim(1+r)2^{-r}\|f\|_2^2.
 \end{aligned}
\]
Taking square roots and summing in $r$ gives
\[
 \left\|\sum_j |F_j|^2\right\|_2
 \lesssim\left(1+\sum_{r\ge2}(1+r)^{1/2}2^{-r/2}\right)\|f\|_2
 \lesssim\|f\|_2.
\]
By \eqref{eq:lp}, the bounds away from the curve and homogeneity,
\[
 \sup_{N\ge1}\left\|T_0f+\sum_{j=1}^N T_jf\right\|_4^4
 \lesssim\|f\|_\infty^2\|f\|_2^2.
\]

\subsection{The weak type $(4/3,4/3)$ estimate}

By Corollary~\ref{prop:single-scale} at $p=2$,
\[
 \sum_{j\ge1}\|T_j\|_{2\to2}
 \lesssim\sum_{j\ge1}\lambda_j^{-1/12}<\infty.
\]
By \eqref{eq:dyadic-limit}, $T_0+\sum_{j\ge1}T_j$ agrees with
$T$ on $\mathcal S(\R^2)$ and defines its $L^2$ extension.
For $f\in L^2\cap L^\infty$, Fatou's lemma along a subsequence
converging almost everywhere gives
\[
 \|Tf\|_4^4\le\liminf_{i\to\infty}
 \left\|T_0f+\sum_{j=1}^{N_i}T_j f\right\|_4^4
 \lesssim\|f\|_\infty^2\|f\|_2^2.
\]

For $f\in L^2\cap L^{4/3}$ and $t>0$ let $E=\{x:|Tf(x)|>t\}$ and
\[
 g(x)=
 \begin{cases}
 Tf(x)/|Tf(x)| & x\in E,\\
 0 & x\notin E.
 \end{cases}
\]
Since $|E|\le t^{-2}\|Tf\|_2^2<\infty$, \eqref{eq:adjoint} and
\eqref{eq:corner-test} give
\[
 t|E|\le|\langle Tf,g\rangle|
 =|\langle f,T^*g\rangle|
 \le\|f\|_{4/3}\|T^*g\|_4
 \lesssim\|f\|_{4/3}|E|^{1/4}.
\]
Hence $\|Tf\|_{4/3,\infty}\lesssim\|f\|_{4/3}$ by density.
Interpolation with the $L^2$ bound and duality give strong type
for $4/3<p<4$. Together with Section~\ref{sec:necessary}, this
proves Theorem~\ref{thm:main}\,\textup{(ii)}.

\begin{remark}
Let $\beta=4\alpha$. For $f,g\in\mathcal S(\R^2)$,
\eqref{eq:adjoint}, \eqref{eq:main-corner-lower} and H\"older's
inequality for Lorentz spaces give
\[
 |\langle Tf,g\rangle|
 \lesssim\|f\|_{4,1}\|T^*g\|_{4/3,\infty}
 \lesssim\|f\|_{4,1}\|g\|_{4/3}.
\]
By duality and density, $T\colon L^{4,1}(\R^2)\to L^4(\R^2)$
is bounded.

For $2<q\le\infty$, $T$ is unbounded from $L^{4,q}(\R^2)$
to $L^{4,\infty}(\R^2)$. Take $p=4$ in Section~\ref{sec:necessary}
and choose the signs in $f_h$ as in \eqref{eq:need-many}.
By \eqref{eq:need-packet-norm} and disjointness of the supports,
\[
 |\{|f_h|>t\}|\lesssim\sum_{\tau_j<t^{-4}}\tau_j\lesssim t^{-4},
 \quad t>0,
\]
where $j$ runs over the $N$ indices in $f_h$.
Thus $\|f_h\|_{4,\infty}\lesssim1$.
Since the $\tau_j$ are dyadic, each nonempty sum is bounded
by twice its largest term. Hence for $2<q<\infty$,
\[
 \begin{aligned}
 \|f_h\|_{4,q}^q
 &\lesssim_q\int_0^\infty t^{q-1}
       \left(\sum_{\tau_j<t^{-4}}\tau_j\right)^{q/4}\,dt\\
 &\lesssim_q\sum_j\tau_j^{q/4}
       \int_0^{\tau_j^{-1/4}}t^{q-1}\,dt\lesssim_q N.
 \end{aligned}
\]
Since $\|f_h\|_4\asymp N^{1/4}$, \eqref{eq:need-many} gives
$\|Tf_h\|_{4,\infty}\gtrsim N^{1/2}$. Thus
\[
 \frac{\|Tf_h\|_{4,\infty}}{\|f_h\|_{4,q}}
 \gtrsim_q N^{1/2-1/q}\longrightarrow\infty
 \quad (2<q\le\infty).
\]
\end{remark}

\section*{Declaration of AI use}

During the preparation of this manuscript, the authors used
GPT-6 Astra to assist with mathematical computations, checking of parts of the proofs, and language
editing. The authors take full responsibility for the mathematical
arguments and the final content of the manuscript.

\section*{Acknowledgments}
J.~Chen, D.~Fan, and M.~Wang were partially supported by the National
Key R\&D Program of China under Grant No.~2022YFA1005703. Additional
support was provided by the National Natural Science Foundation of China
under Grant No.~12571109 (J.~Chen and D.~Fan), Grant No.~12371105
(D.~Fan), and Grant No.~12371100 (M.~Wang).

\end{document}